\documentclass[11pt,a4paper,reqno]{amsart}
\usepackage{amsmath,amssymb,amsthm}
\usepackage[utf8]{inputenc}
\usepackage[a4paper,textwidth=155mm,textheight=241mm,headsep=7mm,headheight=14pt,footskip=11mm,centering]{geometry}
\usepackage{xcolor,needspace}
\definecolor{citeink}{HTML}{164E5B}
\definecolor{refink}{HTML}{1D3F62}
\usepackage[unicode,colorlinks=true,linkcolor=refink,citecolor=citeink,urlcolor=citeink,bookmarksnumbered=true]{hyperref}
\hypersetup{pdftitle={A sharp integral criterion for Ricci pinching at infinity on complete Kahler manifolds},
 pdfsubject={Research manuscript, version 3.19, PDFLaTeX edition},
 pdfauthor={Xu Pang},pdfkeywords={Kahler manifolds, Ricci pinching, Cohn--Vossen inequality, holomorphic bisectional curvature}}
\allowdisplaybreaks[1]
\numberwithin{equation}{section}
\newtheorem{theorem}{Theorem}[section]
\newtheorem{proposition}[theorem]{Proposition}
\newtheorem{corollary}[theorem]{Corollary}
\newtheorem{lemma}[theorem]{Lemma}
\theoremstyle{remark}
\newtheorem{remark}[theorem]{Remark}
\newtheorem{example}[theorem]{Example}
\theoremstyle{definition}
\newtheorem{question}[theorem]{Question}

\DeclareMathOperator{\Ric}{Ric}
\DeclareMathOperator{\Bisec}{Bisec}
\DeclareMathOperator{\AVR}{AVR}
\DeclareMathOperator{\Scal}{Scal}
\DeclareMathOperator{\Rm}{Rm}
\DeclareMathOperator{\Vol}{Vol}
\DeclareMathOperator{\tr}{tr}
\DeclareMathOperator{\supp}{supp}
\DeclareMathOperator{\rank}{rank}
\DeclareMathOperator{\id}{Id}
\newcommand{\ddc}{dd^c}
\newcommand{\dc}{d^c}
\newcommand{\dV}{dV}
\newcommand{\eps}{\varepsilon}
\newcommand{\CC}{\mathbb C}
\newcommand{\RR}{\mathbb R}

\newcommand{\ii}{\sqrt{-1}}

\newcommand{\arxiv}[1]{\href{https://arxiv.org/abs/#1}{arXiv:#1}}
\newcommand{\hexagon}[1]{\href{https://hexagonmath.org/#1}{Hexagon:#1}}
\title[Ricci pinching at infinity]{A sharp integral criterion for Ricci pinching at infinity on complete K{\"a}hler manifolds}
\author{Xu Pang}
\thanks{%
  \hspace*{-1.8em} Xu Pang, School of Mathematical Sciences,
Guizhou Normal University, Guiyang 550025, China.\\
  \quad\textit{Email}\enspace
  \href{mailto:2531528680@qq.com}
  {\textcolor{black}{2531528680@qq.com}}}
\begin{document}

\begin{abstract}
Let $M^n$, $n\ge2$, be a complete noncompact K{\"a}hler manifold with
nonnegative Ricci form $\rho$ and $\int_M\rho^n<\infty$.
Suppose that outside a ball the smallest and largest Ricci eigenvalues
satisfy $\lambda_{\min}\ge\kappa(r)\lambda_{\max}$, where $r$ is the
distance from the center and $\kappa$ is positive and nonincreasing.
We prove that this condition forces $\rho$ to vanish on the same
exterior region for every such manifold if and only if
$\int^\infty\kappa(t)\,dt/t=\infty$. In the convergent case we construct
metrics on $\CC^n$ satisfying this lower bound near infinity, with positive
holomorphic bisectional curvature and any prescribed asymptotic volume
ratio in $(0,1)$. For slowly varying $\kappa$ the bound is asymptotically
attained. For $\kappa(r)=c(\log r)^{-\gamma}$, $c>0$, we prove that the
sharp exponent in the rigidity theorem of Liu--Ni is $\gamma=1$ for
$n\ge3$, extending their result for $n=2$. The key estimate holds under
nonnegative Ricci curvature alone. For every smooth closed semipositive
$(1,1)$-form $\alpha$ positive definite at one point, the integral of
$|\alpha^{n-1}|^{n/(n-1)}$ over balls grows at least logarithmically.
We also prove that the finiteness assumption is automatic under
nonnegative holomorphic bisectional curvature. For divergent weights
we then classify the nonflat
manifolds as unitary flat line bundles over compact flat K{\"a}hler manifolds
with fiber a complete plane of nonnegative, compactly supported Gaussian
curvature.
\end{abstract}
\maketitle

\begingroup
\par
\endgroup

\section{Introduction}\label{sec:intro}

Hamilton conjectured that a complete three-manifold with nonnegative
Ricci curvature is compact or flat if its smallest and largest Ricci
eigenvalues satisfy $\lambda_{\min}\ge c\lambda_{\max}$ for some
constant $c>0$ \cite[Conjecture~3.39]{r2}. The conjecture was settled
by the work of Lott \cite{r19}, Deruelle--Schulze--Simon \cite{r7}
and Lee--Topping \cite{r12}. In higher dimensions Ni
\cite[Problem~1.3]{NiPin} proposed the alternatives of compactness
and Ricci flatness. Yin \cite[Theorem~A(2)]{YinDec} constructed
complete noncompact Riemannian manifolds with uniformly pinched
positive Ricci curvature in every real dimension at least four.
In the K{\"a}hler setting these alternatives persist.
Deng--Ji \cite[Theorem~1.1]{r6} proved that a complete noncompact
K{\"a}hler manifold of complex dimension $n\ge2$ with uniformly pinched
nonnegative Ricci curvature is Ricci-flat. Under nonnegative holomorphic bisectional
curvature, Yin \cite[Theorem~1.1]{r35} proved flatness. In both
theorems the pinching is imposed everywhere with a fixed positive
constant.
Together, these results establish the fixed-pinching background for the problem considered below.

Liu--Ni \cite[Theorem~1.3]{r17} showed that rigidity can persist
when the pinching is imposed only outside a compact set and the
pinching factor tends to zero at infinity. Let $(M^n,g,\omega)$ be
a connected complete noncompact K{\"a}hler manifold of complex dimension
$n\ge2$. Fix $o\in M$, put $r(x)=d_g(o,x)$ and consider the condition
\begin{equation}\label{eq:pin}
 \lambda_{\min}(x)\ge\kappa(r(x))\lambda_{\max}(x)
                      \qquad (r(x)\ge R_0).
\end{equation}
Here $R_0>0$ and $\kappa$ is a positive function. The inequality makes
sense also at points where the Ricci tensor vanishes.
For weights $\kappa(r)=c(\log(2+r))^{-\gamma}$, $c>0$, Liu--Ni
obtained rigidity at $\gamma=1/(n-1)$ assuming Euclidean volume
growth. More precisely, they proved flatness under
nonnegative holomorphic bisectional curvature and Ricci flatness
under nonnegative Ricci curvature and quadratic curvature decay.
For every $\gamma>1$ they also constructed examples with positive
bisectional curvature and $\lambda_{\min}/\lambda_{\max}$ comparable
to $(\log r)^{-\gamma}$ at infinity \cite[Proposition~1.5]{r17}.
These results determine the sharp exponent in complex dimension two.
For $n\ge3$ they leave the interval $1/(n-1)<\gamma\le1$ open.
We prove rigidity throughout this interval.

Write $\Bisec$ for the holomorphic bisectional curvature and $\Rm$
for the Riemann curvature tensor. Let $B_R=B_g(o,R)$,
$V(R)=\Vol_g B_R$, and let $\omega_d$ be the volume of the Euclidean
unit ball in real dimension $d$. Under $\Ric\ge0$, Euclidean volume
growth means that $\AVR(g)=\lim_{R\to\infty}V(R)/(\omega_{2n}R^{2n})$
is positive.

\begin{theorem}\label{thm:log}
Assume Euclidean volume growth and \eqref{eq:pin} with
$\kappa(r)=c(\log(2+r))^{-\gamma}$, where $c>0$ and $0\le\gamma\le1$.
\begin{enumerate}
\item If $\Bisec\ge0$, then $g$ is flat.
\item If $\Ric\ge0$ and $|\Rm|=O(r^{-2})$, then $g$ is Ricci-flat.
\end{enumerate}
For every $\gamma>1$ and $c>0$ there are complete K{\"a}hler metrics
on $\CC^n$ with Euclidean volume growth, $\Bisec>0$ and
$|\Rm|=O(r^{-2})$ satisfying \eqref{eq:pin} for all large $r$.
\end{theorem}

The logarithmic statement already suggests that the relevant quantity is the accumulated pinching on the logarithmic radial scale. The weight $c/(\log r\,\log\log r)$ is smaller at infinity than any
of the weights in the rigidity part of Theorem~\ref{thm:log}.
It gives the same rigidity conclusions under the respective geometric
hypotheses. Like $c/\log r$, it has divergent integral against $dr/r$. For a positive locally integrable weight
$\kappa$ on $[r_*,\infty)$, $r_*>0$, put
\[
 I(\kappa)=\int_{r_*}^{\infty}\kappa(t)\,\frac{dt}{t}.
\]
We take $R_0\ge r_*$ and call the weight divergent or convergent
according as $I(\kappa)$ is infinite or finite. We say that $\kappa$
is slowly varying if $\kappa(bt)/\kappa(t)\to1$ as $t\to\infty$ for
each $b>0$.
Without a volume growth assumption, even uniform pinching outside
a ball need not give global Ricci flatness. A compact flat complex
torus of dimension $n-1$ times a complete plane with nonnegative,
compactly supported Gaussian curvature satisfies \eqref{eq:pin}
near infinity for every weight. The Gaussian curvature may be positive on an open
set (Example~\ref{ex:characters}). We therefore seek a condition
that forces the Ricci tensor to vanish on the very region where
the pinching is imposed.

Let $J$ be the complex structure of $M$. The K{\"a}hler form
$\omega(X,Y)=g(JX,Y)$ and the Ricci form $\rho(X,Y)=\Ric(JX,Y)$
are closed. The eigenvalues of $\rho$ relative to $\omega$ are the
Ricci eigenvalues counted with complex multiplicity. We order them as
$\lambda_{\max}=\lambda_1\ge\cdots\ge\lambda_n=\lambda_{\min}$.
Thus $\rho^n/n!=(\det_\omega\rho)\,\dV_g$, where
$\det_\omega\rho=\lambda_1\cdots\lambda_n$ and $\dV_g$ is Riemannian
volume. The complex rank of $\Ric$ counts the nonzero $\lambda_i$.
We call $\int_M\rho^n$ the top Ricci integral.

\Needspace{8\baselineskip}
\begin{theorem}\label{thm:criterion}
Let $\kappa$ be positive and nonincreasing. The assertion below
holds if and only if $I(\kappa)=\infty$. For every pointed connected
complete noncompact K{\"a}hler manifold $(M^n,g,\omega,o)$ with $\Ric\ge0$
and $\int_M\rho^n<\infty$, and every $R_0\ge r_*$, the implication
\[
 \lambda_{\min}\ge\kappa(r)\lambda_{\max}\ \text{on }\{r\ge R_0\}
 \quad\text{implies}\quad
 \Ric=0\ \text{on }\{r\ge R_0\}
\]
is valid. More precisely, the following hold.
\begin{enumerate}
\item \emph{Divergence.} If $I(\kappa)=\infty$ and \eqref{eq:pin}
holds on such a manifold, then $\rank_{\CC}\Ric\le1$ everywhere.
If $\Ric\not\equiv0$, then $V(R)=O(R^2)$.
\item \emph{Convergence.} If $I(\kappa)<\infty$, then for every
$v\in(0,1)$ there is a complete $U(n)$-invariant K{\"a}hler metric on
$\CC^n$ with $\Bisec>0$, $|\Rm|=O(r^{-2})$,
$\int_{\CC^n}\rho^n<\infty$ and $\AVR(g)=v$. It satisfies
\eqref{eq:pin} with $o=0$ for some $R_0$. If $\kappa$ is slowly
varying, then
\begin{equation}\label{eq:asympt}
 \lim_{r(x)\to\infty}
 \frac{\lambda_{\min}(x)}{\kappa(r(x))\lambda_{\max}(x)}=1.
\end{equation}
\end{enumerate}
\end{theorem}

Finiteness of the top Ricci integral is the top-degree case of a
question of B.~Yang \cite[Question~1.2]{r33} on Yau's proposed
extension of the Cohn--Vossen inequality. The threefold constructed by Liu--Zhu
\cite[Corollary~1.5]{r18} gives a positive-Ricci example with infinite
top Ricci integral, while Datar--Pingali--Seshadri
\cite[Theorem~1.1]{r5} proved finiteness under positive holomorphic
bisectional curvature. We prove in Proposition~\ref{prop:finite} that
\[
                \Bisec\ge0\quad\text{implies}\quad
                \int_M\rho^n<\infty .
\]
No pinching or volume-growth assumption is needed. The proof passes to
noncompact factors of the universal cover, constructs on each factor an
envelope whose second-variation estimate gives a Lipschitz bound and whose
local maximality gives the finite Monge--Amp{\`e}re mass needed by Yin's criterion, and then uses heat
regularization to supply the required approximations
\cite[Proposition~4.6]{r35}. Under $\Ric\ge0$, quadratic Ricci decay
also gives finiteness by \eqref{eq:top-decay}; Dai--Liu
\cite[Theorem~24.1]{DaiLiu} proved the same under $\Ric\ge0$ with
Euclidean volume growth. Consequently, Theorem~\ref{thm:criterion}
removes the curvature-decay assumption in Theorem~\ref{thm:log}\textup{(ii)}
and gives Ricci flatness for all positive nonincreasing divergent weights
(Corollary~\ref{cor:dl}).

The distinction between the two exponents $1/(n-1)$ and $1$ already
appears in the pointwise estimates of Liu--Ni
\cite[(2.3) and Remark~6.1]{r17}. Put
$S=\tr_\omega\rho=\Scal_g/2$, half the real scalar curvature.
For $\Ric\ge0$ we have $S/n\le\lambda_{\max}\le S$, so replacing
$\lambda_{\max}$ by $S$ in \eqref{eq:pin} changes the weight by at
most a dimensional factor. In the radial examples of Liu--Ni only one
Ricci eigenvalue is small relative to the others. If the ratio of
the extreme eigenvalues is $\kappa$, the determinant in these examples
is of order $\kappa S^n$. For the spectrum $(1,\kappa,\ldots,\kappa)$
it is only of order $\kappa^{n-1}S^n$.
With Euclidean volume growth we can work directly with the least
eigenvalue. Rigidity under scalar curvature decay was studied
by Mok--Siu--Yau \cite[Theorem~1.2(1)]{r21}.
Ni's optimal gap theorem \cite[Corollary~1.4]{r23}, with the
correction \cite{r24}, gives
\begin{equation}\label{eq:gap}
 \liminf_{R\to\infty}\frac{R^2}{V(R)}
                         \int_{B_R}S\,\dV_g>0
\end{equation}
on every nonflat $M$ with $\Bisec\ge0$. Liu
\cite[Corollary~5]{r16} gives the corresponding lower bound in
case~\textup{(ii)} of Theorem~\ref{thm:log} when $\Ric\not\equiv0$.
In either case we compare the integral of $S$ over balls with a
radial integral of $\lambda_{\min}$. This gives a direct proof of
rigidity in Theorem~\ref{thm:log} (Sections~\ref{sec:radial}
and~\ref{sec:rigidity}).

For the general criterion we retain the largest $n-1$ eigenvalues
in the determinant. Writing $\Lambda_\rho$ for their geometric mean,
we have on the exterior
\[
 \Lambda_\rho=(\lambda_1\cdots\lambda_{n-1})^{1/(n-1)},\qquad
 \det_\omega\rho\ge\kappa(r)\Lambda_\rho^n .
\]
Only one power of $\kappa$ occurs. We need a lower bound for the
integral of $\Lambda_\rho^n$ that is independent of pinching.
The closedness of $\rho$ allows us to obtain such a bound for
general forms. For a smooth closed semipositive real $(1,1)$-form
$\alpha$, define $\Lambda_\alpha$ as for $\rho$. Under $\Ric_g\ge0$
alone, we prove that for every fixed center
\[
 \liminf_{R\to\infty}\frac1{\log R}
 \int_{B_R}\Lambda_\alpha^n\,\dV_g
 \ \ge\ c_n\int_M\frac{\alpha^n}{n!},
 \qquad c_n>0
\]
(Proposition~\ref{prop:lower}). The radial metrics in
Section~\ref{sec:models} attain this order of growth.
If $\Lambda_\alpha=O(r^{-2})$, the same estimate bounds the top
integral in terms of the asymptotic volume ratio. In particular,
positivity at one point forces Euclidean volume growth. This gives
the volume conclusion of Ni--Shi--Tam \cite[Theorem~5.3, $p=\epsilon=1$]{r25}
under weaker hypotheses (Corollary~\ref{cor:decay}).

The largest eigenvalue of the cofactor endomorphism of $\alpha$ relative to
$\omega$ is $\Lambda_\alpha^{n-1}$. For $n\ge3$ we study the
cofactor relative to the metrics $\alpha+\eps\omega$. Varying
$\eps$ allows the same mass of $\alpha^n$ on a fixed inner ball
to contribute over an interval of logarithmic length comparable
to $\log R$. In his proof for uniform pinching, Yin
\cite[(21.8)--(21.9)]{YinDec} showed that a cofactor error tends to
zero as $\eps\downarrow0$. To retain the logarithmic factor we
estimate its integral over all scales $d\eps/\eps$ in terms of
$\Lambda_\alpha^n$ (Lemma~\ref{lem:cofactor}).

For a nonincreasing $\kappa$, each nonempty superlevel set in
$[R_0,\infty)$ is an interval starting at $R_0$. The estimate on
balls thus gives a lower bound for the integral of
$\kappa(r)\Lambda_\rho^n$ on the exterior. If $I(\kappa)=\infty$,
this lower bound is infinite unless $\rho^n\equiv0$. Under
\eqref{eq:pin} and finiteness of the top Ricci integral we therefore
obtain $\rho^n=0$ everywhere and $\rho=0$ on the exterior
(Corollary~\ref{cor:vanish}). In the interior the
identity $\rho^n=0$ by itself only bounds the complex rank by $n-1$.
In the product of the torus and the plane above, the rank is at
most one and the volume growth can be quadratic. Both bounds hold
whenever $\rho$ is nonzero and compactly supported. In fact the
same conclusion holds for any such closed semipositive form.

\begin{theorem}\label{thm:support}
Suppose $\Ric_g\ge0$. If $M$ carries a nonzero smooth closed
semipositive real $(1,1)$-form $\alpha$ of compact support, then
\[
 \rank_{\CC}\alpha\le1\quad\text{everywhere on }M,\qquad
 V(R)=O(R^2).
\]
\end{theorem}

The rank bound also follows from Dingoyan's $L^2$ Hodge index
lemma \cite[Lemma~3.1.1(2)]{r8}. For a nonzero compactly supported
Ricci form the volume bound is equivalent to \eqref{eq:gap}.
This proves the gap assertion of Liu \cite[Conjecture~2]{r16} for compactly supported Ricci curvature
under $\Ric\ge0$ alone. In particular, in Theorem~\ref{thm:criterion}\textup{(i)} the condition
$\limsup_{R\to\infty}V(R)/R^2=\infty$ suffices for global Ricci
flatness.
For constant exterior pinching under $\Ric\ge0$, Yin's theorem
on incomplete manifolds \cite[Theorem~D(1)]{YinDec} already gives
Ricci flatness on each end, without assuming finiteness of the top
integral. The rank bound in Theorem~\ref{thm:support} then gives
vanishing on the entire region of pinching. For positive holomorphic
bisectional curvature,
Liu--Ni \cite[Theorem~1.4]{r17} proved compactness under uniform
exterior pinching and nonnegative sectional curvature outside a
compact set. As they observed in \cite[footnote~1]{r17},
Datar--Pingali--Seshadri \cite{r5} allow one to drop the sectional
curvature assumption. By Proposition~\ref{prop:finite} and
Theorem~\ref{thm:criterion}, under $\Bisec\ge0$ a single point
of Ricci rank at least two rules out a noncompact example for
any positive nonincreasing divergent weight.

In the remaining nonflat case the image of the Ricci endomorphism
is a complex line wherever $\rho\ne0$. This line is no longer
defined by $\rho$ on the exterior, where $\rho$ vanishes identically.
We show that it extends to a parallel complex line on $M$. In the
resulting local product the curved factor may undergo a rotation
around a loop in the flat base. In the following description
$A_\gamma$ and $b_\gamma$ denote the unitary linear part and the
translation vector of the action on the Euclidean factor.

\Needspace{14\baselineskip}
\begin{theorem}\label{thm:structure}
Suppose $\Bisec\ge0$, and let $\kappa$ be positive and nonincreasing
with $I(\kappa)=\infty$. Then \eqref{eq:pin} holds for some $R_0$ if
and only if $M$ is flat or holomorphically isometric to the metric
quotient
\begin{equation}\label{eq:quotient}
 (E\times\Sigma)/\Gamma,\qquad E=\CC^{n-1},\quad \Sigma=(\CC,h),
 \qquad \gamma(x,z)=(A_\gamma x+b_\gamma,\chi(\gamma)z).
\end{equation}
Here $\Gamma$ acts freely, properly discontinuously and cocompactly on
Euclidean $E$ by holomorphic isometries. The complete conformal metric
$h$ has nonnegative, compactly supported Gaussian curvature $K\not\equiv0$.
The character $\chi:\Gamma\to U(1)$ acts by rotations preserving $h$.
The metric is locally the product metric. In the nonflat case, for
$B=E/\Gamma$ and $V_p(R)=\Vol_g B(p,R)$, every center $p$ satisfies
\begin{equation}\label{eq:balance}
 \lim_{R\to\infty}\frac{V_p(R)}{\pi R^2}
        +\frac{1}{2\pi}\int_M S\,\dV_g=\Vol(B).
\end{equation}
\end{theorem}

If $\pi_1(M)$ is finite, \eqref{eq:pin} in Theorem~\ref{thm:structure}
forces $M$ to be holomorphically isometric to Euclidean $\CC^n$ (Corollary~\ref{cor:finitepi}). Thus on $\CC^n$
the examples in Theorem~\ref{thm:criterion}\textup{(ii)} give the
sharp threshold under $\Bisec\ge0$ even without a volume assumption.
In the nonflat case \eqref{eq:balance} is the area formula of
Hartman \cite{r11} and Shiohama \cite{r30} on the fiber, multiplied
by the volume of the base. Ni \cite{r23} asked about the existence
of the limit of the normalized scalar curvature integral in
\eqref{eq:gap}. Liu \cite[Theorem~2]{r16} proved that the limit
exists under $\Bisec\ge0$. On the quotients \eqref{eq:quotient} it
depends only on the total curvature of the fiber. For fixed base
and fiber, the volumes of balls centered on the zero section are
independent of $\chi$ at every radius. Holomorphic functions detect whether the image of $\chi$ is finite.
If the image has order $m$, then $z^m$ descends to $M$. If the
image is infinite, every holomorphic function on every connected
finite cover is constant
(Proposition~\ref{prop:functions}).

The paper is organized as follows. Section~2 develops the radial integral estimate used in the direct rigidity argument. Section~3 applies this estimate to the logarithmic rigidity theorem under Euclidean volume growth and curvature decay. Section~4 constructs rotationally symmetric metrics realizing every integrable pinching weight and records their asymptotic sharpness. Section~5 proves the logarithmic lower bound for closed semipositive forms and applies it to the integral criterion under finite top Ricci mass. Section~6 treats compactly supported forms, proves automatic finiteness under nonnegative holomorphic bisectional curvature, and derives the quadratic-decay and Euclidean-volume-growth corollaries. Section~7 obtains the global splitting and geometric classification. Section~8 studies volume growth and polynomial-growth holomorphic functions on the resulting quotients. Section~9 concludes with two questions concerning mixed Ricci masses and divergent pinching weights.

\Needspace{10\baselineskip}

\section{A radial integral estimate}\label{sec:radial}

For the comparison with \eqref{eq:gap} we need to integrate the
least Ricci eigenvalue against $r^{2-d}\,\dV_g$, where $d$ is the
real dimension. The radial Ricci curvature bounds this eigenvalue
from above. Along a ray, concavity of the $(d-1)$st root of
the polar volume density gives the required integrability
(Remark~\ref{rem:pole}). Along a minimizing segment the derivative
of this root can become negative before the cut time. We estimate
the resulting loss by the decrease in the normalized polar density.

In this section $(M^d,g)$ is a connected complete noncompact Riemannian
manifold of real dimension $d>2$ with $\Ric\ge0$. Fix $o\in M$ and write
$r=d_g(o,\cdot)$. Let $\omega_d$ be the volume of the Euclidean unit
ball and $|\mathbb S^{d-1}|=d\omega_d$ the area of its boundary. Set
\[
 \AVR(g)=\lim_{R\to\infty}\frac{\Vol_g B(o,R)}{\omega_dR^d},
 \qquad D_o=|\mathbb S^{d-1}|(1-\AVR(g)).
\]
By Bishop--Gromov comparison \cite[Theorem~4.1]{Wei},
$\Vol_g B(x,t)/t^d$ is nonincreasing
in $t$ for every $x\in M$. In particular, $\AVR(g)$ exists in $[0,1]$.
We use the Riemannian measure $\dV_g$ in all $L^p$ norms unless otherwise
specified. Real tensor norms are induced by $g$. For the Levi-Civita
connection $\nabla$ we take $\Delta=\operatorname{div}_g\nabla$ on
functions and define the curvature tensor by
\[
 \Rm(X,Y,Z,W)=g\big((\nabla_X\nabla_Y-\nabla_Y\nabla_X-\nabla_{[X,Y]})Z,W\big).
\]
For orthonormal $X,Y$ the sectional curvature is $\Rm(X,Y,Y,X)$.

In estimates, $C$ and $c$ denote positive constants that may
change from line to line. A subscript such as $d$ in $C_d$ specifies
the dependence. We write $f\sim g$ if $f/g\to1$ in the limit under
consideration.

\begin{proposition}\label{prop:radial}
Let $f$ be a nonnegative measurable function on $M$ with
$f\le\Ric(\nabla r,\nabla r)$ almost everywhere.
If $f\in L^{d/2}(M)$, then
\begin{equation}\label{eq:radLp}
 \int_M r^{2-d}f\,\dV_g
 \le 2D_o+\|f\|_{L^{d/2}(M)}(D_o\log 2)^{1-2/d}.
\end{equation}
If $B=\|r^2f\|_\infty<\infty$, then
\begin{equation}\label{eq:radInf}
 \int_M r^{2-d}f\,\dV_g
 \le (2+B\log 2)D_o .
\end{equation}
\end{proposition}

\begin{proof}
Identify the unit sphere in $T_oM$ with $\mathbb S^{d-1}$ and
denote its area measure by $d\theta$. For $\theta\in\mathbb S^{d-1}$
let $\gamma_\theta(t)=\exp_o(t\theta)$ and let $c(\theta)$ be its cut
time. The cut locus has measure zero \cite[Section~3]{Wei}.
Before the cut time write $\dV_g=J(t,\theta)\,dt\,d\theta$
in polar coordinates. Put
\[
 j(t,\theta)=
 \begin{cases}
 t^{1-d}J(t,\theta),&0<t<c(\theta),\\
 0,&t\ge c(\theta).
 \end{cases}
\]
We write $f(t,\theta)=f(\gamma_\theta(t))$ before the cut time and extend
it by zero thereafter. We suppress $\theta$ along each geodesic.

Fix $0<t<c(\theta)$ and a parallel orthonormal frame
$E_1,\ldots,E_{d-1}$ normal to $\dot\gamma_\theta$. For each $i$,
$\nabla^2 r(E_i(t),E_i(t))$ is the index form of the Jacobi field
with endpoint values $0$ and $E_i(t)$. The trial field
$(s/t)E_i(s)$ has the same endpoints and contributes $1/t$ to the
derivative term. Summing the index form inequalities gives
\[
 \partial_t\log J(t)=\Delta r(\gamma_\theta(t))\le\frac{d-1}{t}
 -\frac1{t^2}\int_0^t s^2\Ric(\dot\gamma_\theta,\dot\gamma_\theta)(s)\,ds .
\]
It follows that $j$ is nonincreasing, with $j(0+)=1$ by the
Euclidean asymptotics $J(t)\sim t^{d-1}$ as $t\downarrow0$. Write
$j_\infty(\theta)=\lim_{t\to\infty}j(t,\theta)$.
For almost every direction the bound on $f$ holds at almost every
$s\in(0,c(\theta))$, by polar integration. In each such direction,
\[
 -j'(t)\ge\frac{j(t)}{t^2}\int_0^t s^2 f(s)\,ds
 \qquad (0<t<c(\theta)).
\]
The extension by zero can only add a downward jump. Hence the integral of
$-j'$ on the open minimizing interval is at most $1-j_\infty$. Since $f$ and
$j$ are nonnegative, Tonelli's theorem \cite[Theorem~2.37(a)]{Folland}
allows us to integrate first in $t$ and gives
\begin{equation}\label{eq:radshift}
 \begin{aligned}
 1-j_\infty
 &\ge \int_0^\infty s^2 f(s)
       \left(\int_s^\infty \frac{j(t)}{t^2}\,dt\right)ds\\
 &\ge \frac12\int_0^\infty s f(s)j(2s)\,ds .
 \end{aligned}
\end{equation}
The last estimate uses $j(t)\ge j(2s)$ on $[s,2s]$, including the case
$2s\ge c(\theta)$.

In polar coordinates $r^{2-d}f\,\dV_g=s f(s)j(s)\,ds\,d\theta$.
Thus we need to replace $j(2s)$ in \eqref{eq:radshift} by $j(s)$.
The difference $b(s,\theta)=j(s,\theta)-j(2s,\theta)$ lies between
$0$ and $j(s,\theta)$. On the logarithmic scale, doubling the radius
is a translation, so the integral of this difference depends only
on the two endpoint values of $j$.
\begin{equation}\label{eq:radloss}
 \int_0^\infty b(s,\theta)\frac{ds}{s}
    =(1-j_\infty(\theta))\log 2 .
\end{equation}
Indeed, on integrating from $\delta$ to $R$ and changing variables in the
second term, we obtain the difference of the integrals of $j(s,\theta)/s$
over $[\delta,2\delta]$ and $[R,2R]$. These integrals tend to
$\log 2$ and $j_\infty(\theta)\log 2$ as $\delta\downarrow0$ and
$R\to\infty$, respectively. To sum over directions, observe that
\[
 \frac{\Vol_g B(o,R)}{R^d}
 =\int_{\mathbb S^{d-1}}\int_0^1 u^{d-1}j(Ru,\theta)\,du\,d\theta
 \ \longrightarrow\ \frac1d\int_{\mathbb S^{d-1}}j_\infty\,d\theta
\]
by dominated convergence. The limit on the left is
$\omega_d\AVR(g)$, so
$\int_{\mathbb S^{d-1}}(1-j_\infty)\,d\theta=D_o$.
By \eqref{eq:radloss} the measure
$d\mu=b(s,\theta)\,ds\,d\theta/s$ has total mass $D_o\log 2$.
Splitting $j(s)=j(2s)+b(s,\theta)$ and integrating
\eqref{eq:radshift} in $\theta$ now gives
\begin{equation}\label{eq:radcost}
 \int_M r^{2-d}f\,\dV_g
 \le 2D_o+\int s^2 f(s,\theta)\,d\mu .
\end{equation}
For \eqref{eq:radLp}, apply H{\"o}lder's inequality using
\[
 \int (s^2 f)^{d/2}\,d\mu
 \le \int_{\mathbb S^{d-1}}\int_0^\infty
 f^{d/2}j(s,\theta)s^{d-1}\,ds\,d\theta
 =\int_M f^{d/2}\,\dV_g .
\]

For \eqref{eq:radInf}, use $s^2 f\le B$ almost everywhere with
respect to $\mu$, since $b\le j$. The last term in
\eqref{eq:radcost} is then at most $BD_o\log 2$.
\end{proof}

Replacing $2s$ by $as$, $a>1$, changes the factor $1/2$ in
\eqref{eq:radshift} to $1-1/a$ and $\log 2$ in
\eqref{eq:radloss} to $\log a$. Thus in \eqref{eq:radInf}
one can replace $2+B\log 2$ by $a/(a-1)+B\log a$. For $B>0$,
taking $a=1+B^{-1/2}$ gives the upper bound $1+2\sqrt B$.
The displayed formula also offers a convenient starting point for further
refinements. We use the choice above because its form is transparent and it
suffices for the applications below. Retaining the parameter $a$, or using more
information about the radial density $j$, may lead to improved constants or
other curvature-integral estimates. We leave these possibilities open.

\Needspace{10\baselineskip}
\begin{remark}[Curvature integrals over balls]\label{rem:pole}
For a nonnegative locally integrable function $f$, let
$A_f(R)=R^{2-d}\int_{B_R}f\,\dV_g$. Since $x\in B_R$ exactly when
$R>r(x)$, Tonelli's theorem \cite[Theorem~2.37(a)]{Folland} gives
\[
 \begin{aligned}
 (d-2)\int_0^\infty A_f(R)\,\frac{dR}{R}
 &=\int_M f(x)\left((d-2)\int_{r(x)}^\infty R^{1-d}\,dR\right)\dV_g(x)\\
 &=\int_M r^{2-d}f\,\dV_g .
 \end{aligned}
\]
Under either hypothesis of
Proposition~\ref{prop:radial}, $A_f(R)\to0$ as $R\to\infty$ by dominated
convergence, since $R^{2-d}\mathbf{1}_{B_R}\le r^{2-d}$.

If $o$ is a pole, $A_f(R)\to0$ holds for $f=\Ric(\nabla r,\nabla r)$
without a decay assumption. Indeed, along each ray
$h=J^{1/(d-1)}$ is positive and satisfies $(d-1)h''+fh\le0$ by the
traced Riccati equation. Concavity on the whole half-line gives
$0\le h'\le h'(0)=1$ and $h/t\le1$. Hence
\[
 \int_0^\infty t^{2-d}fJ\,dt
 \le(d-1)\int_0^\infty (h/t)^{d-2}(-h'')\,dt\le d-1 .
\]
In dimension three this recovers Xu's limit \cite[Lemma~3.2]{r32}.
For a related monotonicity formula with Ricci curvature evaluated
along the gradient of a power of the Green function, see Colding
\cite[Theorem~2.4]{r3}.

At a finite cut time $h'$ can be negative. In a weighted scalar
curvature estimate on a uniformly pinched end, Yin
\cite[Lemma~20.1]{YinDec} splits each minimizing normal segment at
half its cut time and controls the second half by local integral
estimates. In \eqref{eq:radLp} the difference $j(s)-j(2s)$ accounts
for both the loss of minimizing directions and the decrease in density
along segments that still minimize at $2s$. The contribution of
finite cut times is of particular interest in determining the best
dependence on $B$ in \eqref{eq:radInf} for fixed $d$.
\end{remark}

\section{Rigidity under Euclidean volume growth}\label{sec:rigidity}

We return to the K{\"a}hler setting with $d=2n$. We extend $g$ and $\Rm$
by complex multilinearity. In holomorphic coordinates $z^1,\ldots,z^n$
write $g_{i\bar j}=g(\partial_{z^i},\partial_{\bar z^j})$.
With the conventions of Ballmann
\cite[(4.7)--(4.8), (4.59), (4.64)]{Ballmann} for the real metric,
K{\"a}hler form and Ricci form, we have
\[
 g=2\operatorname{Re}(g_{i\bar j}\,dz^i\otimes d\bar z^j),\qquad
 \omega=\ii\,g_{i\bar j}\,dz^i\wedge d\bar z^j,\qquad
 \rho=-\ii\,\partial\bar\partial\log\det(g_{i\bar j}).
\]
Here we sum over the coordinate indices in the first two formulas.
Thus $\dV_g=\omega^n/n!$. Each eigenvalue of $\rho$ relative to
$\omega$ occurs twice in the real Ricci endomorphism, so
$S=\tr_\omega\rho=\Scal_g/2$. As in Liu--Ni \cite[\S1]{r17}, we set
\[
 \dc=\tfrac{\ii}{2}(\bar\partial-\partial),\qquad
 \ddc=\ii\,\partial\bar\partial .
\]
Our Laplacian $\Delta=2\tr_\omega\ddc$ on functions is twice the
complex Laplacian in \cite{r17}.

Under Euclidean volume growth, \eqref{eq:gap} is equivalent to
$\liminf_{R\to\infty}A_S(R)>0$, with $A_S$ as in
Remark~\ref{rem:pole}. The corresponding quantity for
$\lambda_{\min}$ satisfies a different estimate. Under either
set of geometric hypotheses in Theorem~\ref{thm:log},
Proposition~\ref{prop:radial} gives
\begin{equation}\label{eq:radialint}
 \int_0^\infty A_{\lambda_{\min}}(R)\,\frac{dR}{R}
 =\frac1{2n-2}\int_M r^{2-2n}\lambda_{\min}\,\dV_g<\infty .
\end{equation}
The pinching condition compares these two quantities on the same ball.

\begin{proposition}\label{prop:evg}
Under the respective geometric hypotheses of Theorem~\ref{thm:log},
both rigidity conclusions hold for every positive nonincreasing weight
$\kappa$ satisfying $I(\kappa)=\infty$ in \eqref{eq:pin}.
\end{proposition}

\begin{proof}
In case~\textup{(i)} of Theorem~\ref{thm:log}, nonnegative bisectional
curvature and Euclidean volume growth give $\int_M\rho^n<\infty$ by
Liu's top-degree Cohn--Vossen estimate \cite{r15}, as recorded in
\cite[Proposition~2.1]{r17}. Since $\rho$ is semipositive,
\[
 \lambda_{\min}^n\,\dV_g\le\lambda_1\cdots\lambda_n\,\dV_g
       =\frac{\rho^n}{n!} .
\]
Thus $\lambda_{\min}\in L^{d/2}(M)$. In case~\textup{(ii)}, quadratic
curvature decay and smoothness on compact sets give
$\sup_M r^2\lambda_{\min}<\infty$. As
$0\le\lambda_{\min}\le\Ric(\nabla r,\nabla r)$ almost everywhere,
Remark~\ref{rem:pole} gives \eqref{eq:radialint} by \eqref{eq:radLp}
in case~\textup{(i)} and by \eqref{eq:radInf} in case~\textup{(ii)}.

Suppose $g$ is nonflat in case~\textup{(i)} or $\Ric\not\equiv0$ in
case~\textup{(ii)}. Then \eqref{eq:gap} holds. In the first case this
follows from Ni's optimal gap theorem \cite[Corollary~1.4]{r23} and its
correction \cite{r24}. In the second, the bound on the full curvature
tensor, together with $\Ric\ge0$ and Euclidean volume growth, gives
condition~A of \cite[Definition~1]{r16}. The desired lower bound is the
contrapositive of \cite[Corollary~5]{r16}.

Thus $\liminf_{R\to\infty}A_S(R)>0$ by Euclidean volume growth.
On $B_R\setminus B_{R_0}$, monotonicity and \eqref{eq:pin} give
$\lambda_{\min}\ge\kappa(R)\lambda_{\max}\ge\kappa(R)S/n$. Hence
\[
 A_{\lambda_{\min}}(R)
 \ge\frac{\kappa(R)}n
 \left(A_S(R)-R^{2-d}\int_{B_{R_0}}S\,\dV_g\right)
 \ge c\,\kappa(R)
\]
for all sufficiently large $R$, since $d>2$. Integration against
$dR/R$ contradicts \eqref{eq:radialint} when $I(\kappa)=\infty$.
\end{proof}

The role of volume growth in the last comparison is apparent from
\[
 A_S(R)=\frac{V(R)}{R^{2n}}\left(\frac{R^2}{V(R)}
                      \int_{B_R}S\,\dV_g\right).
\]
Consider the product of a compact flat complex torus with the plane
in Example~\ref{ex:characters}, with $0<\theta<1$. The volume grows
quadratically, and $\int_{B_R}S\,\dV_g$ is a positive constant for
all large $R$. Thus \eqref{eq:gap} holds, yet $A_S(R)\to0$.
The comparison with \eqref{eq:radialint} loses its force precisely
because the factor $V(R)/R^{2n}$ tends to zero.

\section{Realization of integrable pinching bounds}\label{sec:models}

In the examples of Liu--Ni \cite[Proposition~1.5]{r17} the small
Ricci eigenvalue is radial and the other $n-1$ eigenvalues agree.
To prescribe a general lower bound for their ratio, we use a volume
coordinate $s$ in the radial family of Wu--Zheng \cite{r31}.
In this coordinate the integral of a profile $p$ against $ds/s$
fixes the asymptotic volume ratio, while $p$ and its integral mean
determine the radial eigenvalue. We can therefore prescribe the tail
of $p$ and adjust the remaining integral separately.

\subsection{Volume coordinates and radial eigenvalues}
For a locally integrable function $p$ on $[0,\infty)$ we write
$\bar p(s)=s^{-1}\int_0^s p(u)\,du$ for its integral mean at $s>0$.
We use the same convention for other real functions of $s$.
For a $U(n)$-invariant metric on $\CC^n$, let $\lambda_{\rm rad}$
and $\lambda_{\rm tan}$ be the Ricci eigenvalues on the complex
radial line $\CC z$ at $z\ne0$ and on its orthogonal complement,
respectively. The latter has multiplicity $n-1$ on that complement.

\Needspace{19\baselineskip}
\begin{lemma}\label{lem:model}
Let $0<a<1$. Suppose $p$ is smooth on $[0,\infty)$, positive on
$(0,\infty)$, and satisfies
\begin{equation}\label{eq:profile}
 p(0)=0,\quad p'(0)>0,\quad
 \int_0^\infty p(s)\frac{ds}{s}=a,\quad \lim_{s\to\infty}p(s)=0.
\end{equation}
Put
\[
 \xi(s)=\int_0^s p(u)\frac{du}{u},\qquad
 W(s)=\int_0^s(1-\xi(u))\,du .
\]
There is a complete $U(n)$-invariant K{\"a}hler metric on $\CC^n$ with
positive holomorphic bisectional curvature, $|\Rm|=O(r^{-2})$ and
$\AVR(g)=(1-a)^n$. In the coordinate $s$ determined by
$\Vol_g B(0,r(s))=\omega_{2n}(2s)^n$, the distance from the origin
and the Ricci eigenvalues satisfy
\begin{equation}\label{eq:distmodel}
 r(s)=\int_0^s\frac{du}{\sqrt{2W(u)}},\qquad
 \sqrt{2s}\le r(s)\le\sqrt{\frac{2s}{1-a}},
\end{equation}
\begin{equation}\label{eq:eigenmodel}
 s\lambda_{\rm rad}=p+(n-1)\bar p,\qquad
 s\lambda_{\rm tan}=\xi+(n-1)\bar\xi .
\end{equation}
For all sufficiently large $s$, $\lambda_{\rm rad}<\lambda_{\rm tan}$.
\end{lemma}

\begin{proof}
Write
$z=(z_1,\ldots,z_n)$, $t=|z|^2$, and let $f(t)$ be the derivative of
the K{\"a}hler potential with respect to $t$. The radial metric coefficient
is $h=(tf)'$. Thus the radial part of the volume measure is proportional
to $h(tf)^{n-1}\,dt=s^{n-1}\,ds$ for $s=tf(t)$.
To prescribe the curvature profile $-th'/h=\xi(s)$ we use
\[
 \frac{d(th)}{ds}=\frac{h+th'}{h}=1-\xi(s).
\]
Hence $th=W(s)$ and $dt/t=ds/W(s)$. The normalization
$t(s)/s\to1$ at the origin gives
\begin{equation}\label{eq:radcoord}
 t(s)=s\exp\left(\int_0^s\left(\frac1{W(u)}-\frac1u\right)du\right).
\end{equation}
Since $\xi(s)<a$ and $\xi\ge0$, we have $(1-a)s\le W(s)\le s$.
At the origin $W(s)=s-p'(0)s^2/2+O(s^3)$ and $W(s)/s$ extends
smoothly with value one. Thus the integrand in \eqref{eq:radcoord}
extends smoothly across zero. We have $t'(0)=1$, $dt/ds=t/W(s)>0$
for $s>0$ and $t(s)\ge s$. This gives a smooth inverse $s=s(t)$ on
$[0,\infty)$.

Now define $f(t)=s(t)/t$ for $t>0$, $f(0)=s'(0)=1$, and
$h(t)=ds/dt$. The matrix
\[
 g_{i\bar j}=f(t)\delta_{ij}+f'(t)\bar z_i z_j
\]
is the complex Hessian of a radial potential with derivative $f$.
The tangential and radial coefficients $f$ and $h=(tf)'$ are positive
and equal to one at the origin. Differentiating $th(t)=W(s(t))$ gives
\begin{equation}\label{eq:xiidentity}
 -\frac{th'(t)}{h(t)}=\xi(s(t)).
\end{equation}
The radial direction is orthogonal to the coordinate spheres, so radial
segments minimize distance from the origin. The radial length element
is $\sqrt{h(t)/(2t)}\,dt=ds/\sqrt{2W(s)}$. This gives
\eqref{eq:distmodel} and completeness. If $\dV_{\rm Euc}$ is Lebesgue
measure in the $z$ coordinates, then $\dV_g=2^n hf^{n-1}\dV_{\rm Euc}$.
The Euclidean ball $\{|z|^2<t\}$ has volume $\omega_{2n}t^n$, so
\[
 \Vol_g B(0,r(s))=
 2^n n\omega_{2n}\int_0^{t(s)} h(t)(tf(t))^{n-1}\,dt
 =\omega_{2n}(2s)^n .
\]
Since $W(s)/s\to 1-a$, we have $r(s)\sim\sqrt{2s/(1-a)}$,
which gives the claimed volume ratio.

At $z\ne0$ choose a unitary frame $e_1,\ldots,e_n$ with $e_1$
radial. Write $R_{i\bar j k\bar l}=\Rm(e_i,\bar e_j,e_k,\bar e_l)$.
For any fixed $i\in\{2,\ldots,n\}$ set
\[
 A=R_{1\bar1 1\bar1},\qquad B=R_{1\bar1 i\bar i},\qquad
 D=R_{i\bar i i\bar i}\qquad\text{(no summation)}.
\]
The stabilizer $U(n-1)$ of $z$ makes $B$ and $D$ independent of $i$.
By \eqref{eq:xiidentity} and the curvature formulas in
\cite[(6.1)--(6.5)]{r17},
\[
 A=\frac{p(s)}s,\qquad
 B=\frac1{s^2}\int_0^s u\xi'(u)\,du=\frac{\bar p(s)}s,\qquad
 D=\frac2{s^2}\int_0^s \xi(u)\,du=\frac{2\bar\xi(s)}s .
\]
Indeed, the primitive $\int_0^t h(u)\,du$ in those formulas is $s(t)$,
and the derivative of $\xi(s(t))$ is $h(t)\xi'(s)$. All three entries
are positive. Write $X=(x,X')$ and $Y=(y,Y')$ in the splitting
$\CC e_1\oplus e_1^\perp$. By $U(n-1)$-invariance the curvature
quartic on $e_1^\perp$ is $D|X'|^4$. Polarization gives
$R_{i\bar i j\bar j}=D/2$ for distinct $i,j>1$ (no summation).
The same invariance and the K{\"a}hler symmetries give
\[
 \Rm(X,\bar X,Y,\bar Y)=
 A|xy|^2+B|xY'+yX'|^2
 +\frac D2\bigl(|X'|^2|Y'|^2+|\langle X',Y'\rangle|^2\bigr).
\]
The right hand side is positive whenever both vectors are nonzero.
At the origin the limiting values are $A=D=p'(0)$ and $B=p'(0)/2$.
At infinity $A,B,D=O(s^{-1})$, hence $|\Rm|=O(r^{-2})$.

Tracing gives $\lambda_{\rm rad}=A+(n-1)B$ and
$\lambda_{\rm tan}=B+D+(n-2)D/2=B+nD/2$. Since $p(u)=u\xi'(u)$,
integration by parts gives $\bar p=\xi-\bar\xi$, proving
\eqref{eq:eigenmodel}. As $p(s)\to0$
and $\xi(s)\uparrow a$, the means converge to the same respective limits.
In particular,
\begin{equation}\label{eq:modeltail}
 s\lambda_{\rm rad}\longrightarrow0,\qquad
 s\lambda_{\rm tan}\longrightarrow na,\qquad
 s\lambda_{\rm tan}\le na .
\end{equation}
This proves the asserted ordering at infinity.
\end{proof}

\begin{remark}[Mixed Ricci integrals and the pinching ratio]\label{rem:top}
Write
\[
 \mathcal M_j(R)=\frac1{n!}\int_{B_R}\rho^j\wedge\omega^{n-j}
 \quad(0\le j\le n),\qquad \mathcal M_0(R)=V(R).
\]
Yang \cite[Question~1.2 and Theorem~3.6]{r33} asked whether
$\mathcal M_j(R)=O(R^{2(n-j)})$ for $1\le j\le n$ and proved
these bounds for rotationally invariant metrics on $\CC^n$ with
nonnegative bisectional curvature. For the metrics of
Lemma~\ref{lem:model}, a single function determines both the mixed
integrals on balls centered at the origin and the pinching ratio.
Put $G(s)=s\lambda_{\rm tan}(s)$. Then $G(0)=0$ and
$G'=\lambda_{\rm rad}$ by \eqref{eq:eigenmodel}, since
$s\bar\xi'=\xi-\bar\xi=\bar p$. For $s>0$ and $\tau\ge0$, the radial
and tangential eigenvalues of $\omega+\tau\rho$ relative to $\omega$
are $1+\tau G'$ and $1+\tau G/s$, respectively.
Using $V(r(s))=2^n\omega_{2n}s^n$, we obtain
\[
 \begin{aligned}
 \sum_{j=0}^n\binom nj\tau^j\mathcal M_j(r(s))
 &=\frac1{n!}\int_{B_{r(s)}}(\omega+\tau\rho)^n\\
 &=2^n n\omega_{2n}\int_0^s (u+\tau G(u))^{n-1}(1+\tau G'(u))\,du\\
 &=2^n\omega_{2n}(s+\tau G(s))^n .
 \end{aligned}
\]
Comparing coefficients gives
$\mathcal M_j(r(s))=2^n\omega_{2n}s^{n-j}G(s)^j$. In particular,
at every radius $R>0$,
\begin{equation}\label{eq:radmixed}
 \mathcal M_j(R)=V(R)^{1-j/n}\mathcal M_n(R)^{j/n}
 \qquad(1\le j<n).
\end{equation}

By \eqref{eq:modeltail}, $\mathcal M_n(\infty):=\lim_{R\to\infty}
\mathcal M_n(R)=2^n\omega_{2n}(na)^n$. For large $s$,
$\lambda_{\min}=G'$ and $\lambda_{\max}=G/s$. Thus the pinching
ratio is the logarithmic derivative of $G$ with respect to $s$.
Since $\mathcal M_n(r(s))$ is proportional to $G(s)^n$, we obtain
\begin{equation}\label{eq:radweight}
 \int_s^\infty\frac{\lambda_{\min}(u)}{\lambda_{\max}(u)}\frac{du}{u}
 =\int_s^\infty\frac{G'(u)}{G(u)}\,du
 =\frac1n\log\frac{\mathcal M_n(\infty)}{\mathcal M_n(r(s))}.
\end{equation}
Here the eigenvalues at $u$ are evaluated at distance $r(u)$. The ratio
is also integrable near infinity against $dr/r$, since $sr'(s)/r(s)\to1/2$.
Thus any measurable lower bound $\kappa>0$ for this ratio near
infinity is integrable there against $dr/r$, even if it oscillates.
\end{remark}

\subsection{Prescribing a lower bound and a volume ratio}
By \eqref{eq:eigenmodel} and \eqref{eq:modeltail}, it suffices to make
both $p(s)$ and $\bar p(s)$ dominate $a\kappa(r(s))$ near infinity.
The distance $r(s)$ itself depends on the profile we seek.
Since $\kappa$ is nonincreasing, the bound $r(s)\ge\sqrt{2s}$
in \eqref{eq:distmodel} allows us to prescribe the larger quantity
$a\kappa(\sqrt{2s})$ independently of the profile.

\begin{proof}[Proof of Theorem~\ref{thm:criterion}\textup{(ii)}]
Fix $v\in(0,1)$ and put $a=1-v^{1/n}$. We first smooth the weight on
one side, so that the lower bound holds even at its discontinuities.
Extend $\kappa$ to $(0,r_*)$ by the constant $\kappa(r_*)$. Choose
$\eta\in C_c^\infty((0,1))$ nonnegative with integral one and set
\begin{equation}\label{eq:modelconv}
 H(s)=\int_0^1\eta(u)\kappa(e^{-u}\sqrt{2s})\,du,\qquad s>0 .
\end{equation}
In the variable $y=\log\sqrt{2s}$ this is the convolution of
$y\mapsto\kappa(e^y)$ with $\eta$. Thus $H$ is smooth and
nonincreasing. Since $0<u<1$ on the support of $\eta$,
\begin{equation}\label{eq:modelsqueeze}
 \kappa(\sqrt{2s})\le H(s)\le\kappa(e^{-1}\sqrt{2s}).
\end{equation}
The substitution $t=e^{-1}\sqrt{2s}$ gives $ds/s=2\,dt/t$.
Hence $I(\kappa)<\infty$ implies $\int_1^\infty H(s)\,ds/s<\infty$
and $H(s)\to0$.

To keep the integral in \eqref{eq:profile} equal to $a$, take $T$
so large that $\int_T^\infty H(s)\,ds/s<1$. Choose a smooth cutoff
$0\le\zeta\le1$ equal to zero on $[0,T]$ and to one on $[2T,\infty)$.
The function $se^{-s}$ has integral one against $ds/s$, so we can
supply the remaining mass by setting
\[
 p(s)=a\zeta(s)H(s)+\delta se^{-s},\qquad
 \delta=a\left(1-\int_0^\infty\zeta(s)H(s)\frac{ds}{s}\right)>0 .
\]
Here $\zeta H$ is extended by zero at $s=0$. Then $p$ satisfies
\eqref{eq:profile}, with $p'(0)=\delta$. For $s\ge2T$ we have
$p(s)\ge aH(s)$. The same inequality holds eventually for $\bar p$.
Indeed, with $m_0=\int_0^{2T}p(u)\,du>0$, monotonicity of $H$ gives
\[
 s\bar p(s)\ge m_0+a(s-2T)H(s)\ge asH(s)
\]
as soon as $2TaH(s)\le m_0$. Lemma~\ref{lem:model} and
Remark~\ref{rem:top} give the required curvature properties, volume ratio
and finite top Ricci integral. Using \eqref{eq:modeltail} and
\eqref{eq:distmodel}, we obtain for all sufficiently large $s$
\begin{equation}\label{eq:modelpin}
 \frac{\lambda_{\min}}{\lambda_{\max}}
 =\frac{p+(n-1)\bar p}{\xi+(n-1)\bar\xi}
 \ge H(s)\ge\kappa(\sqrt{2s})\ge\kappa(r(s)).
\end{equation}

Now assume that $\kappa$ is slowly varying. By \eqref{eq:distmodel}
and \eqref{eq:modelsqueeze}, both $H(s)$ and $\kappa(r(s))$ lie between
$\kappa(\sqrt{2s/(1-a)})$ and $\kappa(e^{-1}\sqrt{2s})$.
The arguments differ by a fixed factor, so $H(s)\sim\kappa(r(s))$.
Since $d/dy=2s\,d/ds$, differentiating the convolution on its smooth
factor and using $\int_0^1\eta'=0$ gives
\[
 2sH'(s)=\int_0^1\eta'(u)
 \bigl(\kappa(e^{-u}\sqrt{2s})-\kappa(\sqrt{2s})\bigr)\,du .
\]
The difference in parentheses is bounded between zero and
$\kappa(e^{-1}\sqrt{2s})-\kappa(\sqrt{2s})=o(H(s))$, so
$sH'(s)/H(s)\to0$. Integrating $H'/H\ge-1/(2s)$ for large $s$
gives $H(s)\ge cs^{-1/2}$ for some $c>0$. Thus $p(s)/H(s)\to a$,
and both $\int_0^s p(u)\,du$ and $sH(s)$ tend to infinity.
Since $(sH)'\sim H>0$, l'H\^opital's rule gives
\[
 \lim_{s\to\infty}\frac{\bar p(s)}{H(s)}
 =\lim_{s\to\infty}\frac{p(s)}{H(s)+sH'(s)}=a .
\]
Substituting the two limits into the equality in \eqref{eq:modelpin}
gives \eqref{eq:asympt}.
\end{proof}

\subsection{Sharpness and iterated logarithms}

\begin{proof}[Proof of Theorem~\ref{thm:log}]
For $\gamma\ge0$ the integral of $c(\log(2+r))^{-\gamma}$ against
$dr/r$ near infinity diverges precisely when $\gamma\le1$.
Proposition~\ref{prop:evg} gives the two rigidity statements, and
Theorem~\ref{thm:criterion}\textup{(ii)} supplies the examples for
$\gamma>1$.
\end{proof}

At the critical exponent, a power of $\log\log r$ can decide
whether the Ricci tensor must vanish near infinity. For this exterior
conclusion Corollary~\ref{cor:vanish} below allows even $\AVR(g)=0$.

\begin{corollary}\label{cor:iterlog}
Let $\kappa$ be positive on $[R_0,\infty)$ and suppose that for
some $c>0$ and $\beta\in\RR$,
\[
 \kappa(r)=\frac{c}{\log r\,(\log\log r)^\beta}
 \qquad\text{for all sufficiently large }r .
\]
If $\beta\le1$, then \eqref{eq:pin} implies $\Ric=0$ on
$\{r\ge R_0\}$ whenever $\Ric\ge0$ and $\int_M\rho^n<\infty$.
If $\beta>1$, then for each $v\in(0,1)$ the examples of
Theorem~\ref{thm:criterion}\textup{(ii)} satisfy \eqref{eq:pin}
for all large $r$ and $\lambda_{\min}/\lambda_{\max}\sim\kappa(r)$.
\end{corollary}

\begin{proof}
The displayed weight is eventually decreasing and slowly varying.
The substitution $u=\log\log r$ reduces its tail integral to
$c\int^\infty u^{-\beta}\,du$. For $\beta\le1$ apply
Corollary~\ref{cor:vanish} to $\rho$ on a tail where $\kappa$ is
decreasing. It gives $\lambda_{\min}\equiv0$ on all of $M$.
The original inequality \eqref{eq:pin} and positivity of $\kappa$
now give $\lambda_{\max}=0$ on the entire region $\{r\ge R_0\}$.
For $\beta>1$ apply Theorem~\ref{thm:criterion}\textup{(ii)}
to the decreasing tail.
\end{proof}

\begin{remark}[Limits of asymptotic prescription]\label{rem:tailbound}
Slow variation is used only for \eqref{eq:asympt}. In the class of
Lemma~\ref{lem:model}, positivity of $p$ gives $\bar p(s)\ge c_1/s$
for large $s$. Since $n\ge2$, \eqref{eq:eigenmodel} and
\eqref{eq:modeltail} give $\lambda_{\min}/\lambda_{\max}\ge c_2r^{-2}$
near infinity. Hence a weight such as $e^{-r}$ cannot be realized
asymptotically in this class.
\end{remark}

\section{A logarithmic lower bound for closed forms}\label{sec:lower}

For the metrics of Section~\ref{sec:models} the radial Ricci
eigenvalue is $o(r^{-2})$ and each tangential eigenvalue is of
order $r^{-2}$. By
Remark~\ref{rem:top} the determinant is integrable. The product
of the tangential eigenvalues, raised to the power $n/(n-1)$, is of
order $r^{-2n}$ and its integral over $B_R$ grows like $\log R$.
Keeping the largest $n-1$ eigenvalues makes this second quantity
available on any K{\"a}hler manifold.

Under nonnegative Ricci curvature and nonnegative quadratic
orthogonal bisectional curvature, Liu--Ni
\cite[Lemma~4.1 and Theorem~4.2]{r17} proved that a smooth closed
real $(1,1)$-form $\alpha$ in $L^n$ satisfies $\int_M\alpha^n=0$.
If $\alpha$ is semipositive, it follows that $\alpha^n\equiv0$.
For semipositive forms we obtain a quantitative obstruction to
integrability under $\Ric_g\ge0$ alone. A positive amount of top
mass on a fixed ball forces at least logarithmic growth of the integral of
$|\alpha^{n-1}|_\omega^{n/(n-1)}$ on expanding balls, whatever
the volume growth of the manifold.

\subsection{The estimate and its consequence for pinching}
\begin{proposition}\label{prop:lower}
Let $(M^n,g,\omega)$ be a connected complete noncompact K{\"a}hler manifold
of complex dimension $n\ge2$ with $\Ric_g\ge0$. For a smooth closed
semipositive real $(1,1)$-form $\alpha$, let $x_1\ge\cdots\ge x_n$ be
its eigenvalues relative to $\omega$ and put
\[
 \Lambda_\alpha=(x_1\cdots x_{n-1})^{1/(n-1)}.
\]
There is a constant $c_n>0$ depending only on $n$ such that for
every fixed center $o\in M$
\begin{equation}\label{eq:lower}
 \liminf_{R\to\infty}\frac{1}{\log R}\int_{B_R}\Lambda_\alpha^n\,\dV_g
       \ \ge\ c_n\int_M\frac{\alpha^n}{n!}.
\end{equation}
For $n\ge3$ one may take
\[
 c_n=\frac{n}{2(n-1)}.
\]
If the top integral is infinite, the quotient on the left of
\eqref{eq:lower} tends to infinity.
\end{proposition}

In a unitary frame diagonalizing $\alpha$, the coefficients of
$\alpha^{n-1}/(n-1)!$ in the induced basis of diagonal forms are
$\prod_{j\ne i}x_j$ for $1\le i\le n$. Their maximum is
$\Lambda_\alpha^{n-1}$. Thus
$\Lambda_\alpha^n$ and $|\alpha^{n-1}|_\omega^{n/(n-1)}$ are comparable
up to dimensional constants.

The order $\log R$ in \eqref{eq:lower} is sharp. Take $\alpha=\rho$
and $o=0$ in the examples of Section~\ref{sec:models}. In the volume
coordinate $s$ of Lemma~\ref{lem:model}, we have
$\Lambda_\rho=\lambda_{\rm tan}\sim na/s$ for large $s$. Hence
\[
 \Lambda_\rho^n\,\frac{d}{ds}\Vol_g B(0,r(s))
 \sim \frac{2^n n\omega_{2n}(na)^n}{s}.
\]
Since $sr'(s)/r(s)\to1/2$, the derivative of
$\int_{B_R}\Lambda_\rho^n\,\dV_g$ with respect to $\log R$
tends to $2n\mathcal M_n(\infty)$ by Remark~\ref{rem:top}.
Integration gives
\[
 \lim_{R\to\infty}\frac{1}{\log R}\int_{B_R}\Lambda_\rho^n\,\dV_g
 = 2^{n+1}n\omega_{2n}(na)^n
 = 2n\int_{\CC^n}\frac{\rho^n}{n!}.
\]
Even within the class of metrics of Euclidean volume growth, the
coefficient in \eqref{eq:lower} can therefore be at most $2n$.

\begin{corollary}\label{cor:vanish}
Let $M$ and $\alpha$ be as in Proposition~\ref{prop:lower}. Suppose
${\int_M\alpha^n<\infty}$ and
\begin{equation}\label{eq:formpin}
 x_n\ge\kappa(r)x_1\qquad\text{on }\{r\ge R_0\}
\end{equation}
for a positive nonincreasing weight $\kappa$ with $I(\kappa)=\infty$.
Then $x_n\equiv0$ on $M$ and $\alpha=0$ on $\{r\ge R_0\}$.
\end{corollary}

\begin{proof}
Write $\Lambda=\Lambda_\alpha$. Since $\Lambda\le x_1$,
\eqref{eq:formpin} gives, on the exterior,
\[
 \kappa(r)\Lambda^n\le x_n\Lambda^{n-1}=\det_\omega\alpha,
 \qquad (\det_\omega\alpha)\,\dV_g=\frac{\alpha^n}{n!}.
\]
Thus $\kappa(r)\Lambda^n$ is integrable there. If $x_n>0$ somewhere, the
right side of \eqref{eq:lower} is positive. After removing the fixed
inner ball and increasing $R_1>R_0$, we obtain
\[
 \int_{\{R_0\le r<R\}}\Lambda^n\,\dV_g
 \ge c\int_{R_1}^{R}\frac{dt}{t}\qquad(R\ge R_1)
\]
for some $c>0$. This estimate controls the mass from $R_0$ up to $R$ and gives no
information on a short annulus about $R$. Monotonicity of $\kappa$
is useful here because each superlevel set $\{t\ge R_0:\kappa(t)>u\}$,
$u>0$, is an interval starting at $R_0$ or is empty. If it does not
extend beyond $R_1$, the right-hand side below is zero. Otherwise
we apply the estimate at its upper endpoint, using monotone
convergence if the interval is unbounded. Since distance spheres
have zero volume, we obtain
\[
 \int_{\{r\ge R_0:\kappa(r)>u\}}\Lambda^n\,\dV_g
 \ge c\int_{\{t\ge R_1:\kappa(t)>u\}}\frac{dt}{t}.
\]
Integrating over $0<u<\infty$ and applying Tonelli's theorem gives
\[
 \int_{\{r\ge R_0\}}\kappa(r)\Lambda^n\,\dV_g
 \ge c\int_{R_1}^\infty\kappa(t)\,\frac{dt}{t}=\infty.
\]
This contradiction gives $x_n\equiv0$. Now \eqref{eq:formpin}
forces $x_1=0$ throughout the specified exterior.
\end{proof}

\subsection{Harmonic projection of the cofactor trace}
To prove \eqref{eq:lower}, we use the closedness of $\alpha^{n-1}$
to compare the trace of the cofactor with its trace-free part.
The comparison leaves a harmonic function undetermined. The role
of this function depends on the dimension, so we first make the
comparison in an arbitrary K{\"a}hler metric.

Fix a K{\"a}hler form $\eta$ on $M$ and an open set $\Omega\Subset M$.
We identify
real $(1,1)$-forms with Hermitian endomorphisms using $\eta$ and
write $\langle\cdot,\cdot\rangle_\eta$ for their Hilbert--Schmidt
inner product. The norm $\|\cdot\|_2$ on $\Omega$ uses the measure
$d\mu_\eta=\eta^n/n!$ for both functions and endomorphisms.

Since $\Delta_\eta=2\tr_\eta\ddc$, a real function in
$L^2(\Omega,d\mu_\eta)$ is distributionally $\eta$-harmonic precisely
when it is orthogonal to
\[
 \{\,\tr_\eta\ddc\phi:\phi\in C_c^\infty(\Omega,\RR)\,\}.
\]
The harmonic subspace is therefore closed, and its elements are
smooth in $\Omega$ by elliptic regularity. Write $\Pi_{\eta,\Omega}$
for the orthogonal projection onto this subspace. Its kernel is the
$L^2$ closure of the displayed set of traces. No boundary regularity
is required.

Let $A$ be the cofactor endomorphism of $\alpha$ relative to $\eta$.
In an $\eta$-unitary frame diagonalizing $\alpha$, write $d_i$ for
the eigenvalues of $\alpha$. Then $A$ has diagonal entries
$a_i=\prod_{j\ne i}d_j$, including at points of degeneracy. Put
\[
 f=\frac1n\tr A,\qquad A^\circ=A-f\id .
\]
For $\eta=\omega$ the largest eigenvalue of $A$ is
$\Lambda_\alpha^{n-1}$. Since $\alpha^{n-1}$ is closed, the pairing
of the full cofactor $A$ with $\ddc\phi$ integrates to zero for every
test function $\phi$. Splitting this pairing into its trace and
trace-free parts controls the component of $f$ orthogonal to harmonic
functions.

\begin{lemma}\label{lem:projection}
With this notation,
\begin{equation}\label{eq:projection}
 \int_\Omega |f-\Pi_{\eta,\Omega}f|^2\,d\mu_\eta
 \le\frac{n-1}{n}\int_\Omega |A^\circ|_\eta^2\,d\mu_\eta .
\end{equation}
\end{lemma}
\begin{proof}
For $\phi\in C_c^\infty(\Omega,\RR)$ set $F=\ddc\phi$ and
$F^\circ=F-(\tr_\eta F)\id/n$. In a frame diagonalizing $\alpha$,
the coefficient of the $i$th diagonal entry of $F$ in
$\alpha^{n-1}\wedge F/(n-1)!$ relative to $d\mu_\eta$ is $a_i$.
Diagonalizing $F$ instead gives the second identity below.
Both wedge products integrate to zero by Stokes' theorem, since
$F=d(\dc\phi)$ and $\alpha$, $\eta$ and $F$ are closed.
\begin{align*}
 \int_\Omega\langle A,F\rangle_\eta\,d\mu_\eta
 &=\int_\Omega\frac{\alpha^{n-1}\wedge F}{(n-1)!}=0,\\
 \int_\Omega\big((\tr_\eta F)^2-|F|_\eta^2\big)\,d\mu_\eta
 &=\int_\Omega\frac{F^2\wedge\eta^{n-2}}{(n-2)!}=0 .
\end{align*}
The second identity and $|F^\circ|_\eta^2
=|F|_\eta^2-(\tr_\eta F)^2/n$ give
$\|F^\circ\|_2^2=(n-1)\|\tr_\eta F\|_2^2/n$. The first now yields
\[
 \left|\int_\Omega f\,\tr_\eta F\,d\mu_\eta\right|
 =\left|\int_\Omega\langle A^\circ,F^\circ\rangle_\eta\,d\mu_\eta\right|
 \le\sqrt{\frac{n-1}{n}}\|A^\circ\|_2\,\|\tr_\eta F\|_2 .
\]
By density in $\ker\Pi_{\eta,\Omega}$, the supremum of the
left-hand side over traces of unit $L^2$ norm is
$\|f-\Pi_{\eta,\Omega}f\|_2$. Squaring gives \eqref{eq:projection}.
\end{proof}

We use Lemma~\ref{lem:projection} in two ways.
In dimension two the harmonic part itself controls the top-degree contribution.
We apply the lemma on a sequence of expanding balls. In higher
dimensions we vary the metric on each large ball. We will find a
range of scales on which the harmonic part is uniformly small
on a fixed inner ball.

\subsection{Summation over balls in complex dimension two}
\begin{proof}[Proof of Proposition~\ref{prop:lower} for $n=2$]
Take $\eta=\omega$. The cofactor eigenvalues are $x_2,x_1$, so
$f=(x_1+x_2)/2$ and $|A^\circ|_\omega^2=(x_1-x_2)^2/2$. Thus
$f^2-\tfrac12|A^\circ|_\omega^2=x_1x_2$. Orthogonality and
Lemma~\ref{lem:projection} give
\begin{equation}\label{eq:surface}
 \|\Pi_{\omega,\Omega}f\|_2^2
 =\|f\|_2^2-\|f-\Pi_{\omega,\Omega}f\|_2^2
 \ge \int_\Omega\frac{\alpha^2}{2}.
\end{equation}
Fix $R_*>0$. For every $R\ge R_*$ the squared norm of the
projection on $B_R$ is therefore at least $\int_{B_{R_*}}\alpha^2/2$.
To sum this inequality over dyadic radii we need to know how much
a fixed annulus contributes to the projection on each larger ball.

Set $R_j=2^jR_*$, $D_0=B_{R_*}$,
$D_j=B_{R_j}\setminus B_{R_{j-1}}$ for $j\ge1$, and
$m_j=\int_{D_j}f^2\,\dV_g$. For each $t>0$, choose a point $z$ at
distance $3t/2$ along a ray from $o$. Then
$B(z,t/2)\subset B_{2t}\setminus B_t$ and $B_t\subset B(z,5t/2)$.
Bishop--Gromov comparison gives
$\Vol B(z,t/2)\ge5^{-4}V(t)$. In particular,
\[
 V(t)\le qV(2t),\qquad q=(1+5^{-4})^{-1}<1 .
\]

Fix an integer $J\ge1$. By duality, $\|\Pi_{\omega,B_{R_J}}f\|_2$
is the supremum of $|\int_{B_{R_J}}fv\,\dV_g|$ over real harmonic
functions $v$ of unit norm in $L^2(B_{R_J},\dV_g)$. Fix such a $v$.
To apply Li--Schoen on a ball $B_g(x,s)$ here and below, we
may take a smooth compact domain containing $\overline B_g(x,6s)$
in its interior as the ambient manifold. The intrinsic $s$-ball
is unchanged, the boundary is more than $5s$ from $x$ as required
in \cite[Theorems~1.1 and~2.1]{r13}, and subharmonicity is needed
only on the $s$-ball.
The inequality \cite[Theorem~2.1]{r13} applied
to $v^2$ with $p=1$ and $\tau=1/4$ gives
$\sup_{B_{R_{J-1}}}|v|\le C V(R_J)^{-1/2}$. Thus for $j<J$,
\[
 \int_{D_j}|fv|\,\dV_g
 \le C\left(\frac{V(R_j)}{V(R_J)}\right)^{1/2}\sqrt{m_j}
 \le C q^{(J-j)/2}\sqrt{m_j}.
\]
For $j=J$ the last bound follows from Cauchy--Schwarz alone. Summing
and taking the supremum over $v$, we obtain by \eqref{eq:surface}
\[
 \int_{B_{R_*}}\frac{\alpha^2}{2}
 \le\|\Pi_{\omega,B_{R_J}}f\|_2^2
 \le C\left(\sum_{j=0}^J q^{(J-j)/2}\sqrt{m_j}\right)^2
 \le C'\sum_{j=0}^J q^{(J-j)/2}m_j .
\]
In the last step we used Cauchy--Schwarz with weights
$q^{(J-j)/2}$, whose sum over $0\le j\le J$ is at most
$(1-\sqrt q)^{-1}$. For each fixed $j$ the sum over $J\ge j$
has the same bound. Sum over $1\le J\le N$, interchange the sums and use
$f\le x_1=\Lambda_\alpha$ to get
\[
 N\int_{B_{R_*}}\frac{\alpha^2}{2}
 \le C\sum_{j=0}^N m_j\le C\int_{B_{R_N}}\Lambda_\alpha^2\,\dV_g
\]
with a dimensional constant. Choose $R_N\le R<R_{N+1}$. Divide by
$\log R$ and take the lower limit as $R\to\infty$. Since
$N/\log R\to1/\log2$, letting $R_*\to\infty$ proves \eqref{eq:lower}.
\end{proof}

\noindent\textit{A direct argument for \eqref{eq:surface}.}
For $\phi\in C_c^\infty(\Omega,\RR)$, Stokes' theorem and
$4\det H\le(\tr H)^2$ for every Hermitian $2\times2$ matrix give
\[
 \int_\Omega\frac{\alpha^2}{2}
 =\int_\Omega\frac{(\alpha-\ddc\phi)^2}{2}
 \le\int_\Omega\left(f-\tfrac12\tr_\omega\ddc\phi\right)^2\,\dV_g.
\]
As $\phi$ varies, the functions $\tfrac12\tr_\omega\ddc\phi$ are
dense in $\ker\Pi_{\omega,\Omega}$. Thus the infimum on the right
is $\|\Pi_{\omega,\Omega}f\|_2^2$.

\subsection{Integrating the cofactor error in higher dimensions}
Assume $n\ge3$ and write $\Lambda=\Lambda_\alpha$. The identity
behind \eqref{eq:surface} is special to surfaces. In a fixed metric
the squared norm of the cofactor has degree $2n-2$ in $\alpha$,
whereas the determinant has degree $n$. We shall keep the ball
$B_R$ fixed and recover the mass of an inner ball repeatedly by
varying the metric. Put
\[
 \eta_\eps=\alpha+\eps\omega,\qquad
 P_\eps=\prod_{i=1}^n(x_i+\eps),\qquad
 d\mu_{\eta_\eps}=P_\eps\,\dV_g,\qquad \eps>0.
\]
Let $A_\eps$ be the cofactor of $\alpha$ relative to $\eta_\eps$
and $f_\eps$ its normalized trace. Scaling $\alpha$ and $\eps$ by the
same positive factor leaves $A_\eps$ unchanged and scales $P_\eps$ by
the $n$th power of that factor. This gives two densities of degree $n$
relative to $\dV_g$,
\[
 F_\eps=P_\eps f_\eps^2,\qquad E_\eps=P_\eps|A_\eps^\circ|_{\eta_\eps}^2.
\]

To see why these two densities occur together, fix an open set
$U\Subset M$ inside $B_R$ and let
$h_{\eps,R}=\Pi_{\eta_\eps,B_R}f_\eps$. The triangle inequality on
$U$ and Lemma~\ref{lem:projection} on $B_R$ give
\begin{equation}\label{eq:two-costs}
 \left(\int_U F_\eps\,\dV_g\right)^{1/2}
 \le \left(\frac{n-1}{n}\int_{B_R}E_\eps\,\dV_g\right)^{1/2}
       +\|h_{\eps,R}\|_{L^2(U,d\mu_{\eta_\eps})}.
\end{equation}
As $\eps\downarrow0$, the square of the left side tends to
$\int_U\alpha^n/n!$ by Lemma~\ref{lem:cofactor}.
The squared harmonic norm on the right is bounded by
$C_U\eps^{-n}R^{-1}\int_{B_R}\Lambda^n\,\dV_g$
(Lemma~\ref{lem:localharm}). Thus $\eps$ must also be large enough
for this term to be negligible. Along a sequence realizing a finite
lower limit in \eqref{eq:lower}, the integral of $\Lambda^n$ is
$O(\log R)$. On such a sequence both requirements hold throughout
\[
 R^{-1/n+\delta}\le\eps\le R^{-\delta},
 \qquad 0<\delta<\frac{1}{2n}.
\]
The same inner mass then contributes over an interval of length
$(1/n-2\delta)\log R$ in $\log\eps$. We need to bound the total
contribution of $E_\eps$ on this interval.

The shifted metric and the squared deviation of its cofactors occur
in Yin \cite[Section~21.3]{YinDec}. After he modifies the form near
the inner boundary of an end, the integrand defining $e_t^2$ in
\cite[(21.9)]{YinDec} is exactly $E_\eps$ for $t=\eps$. Under the hypotheses of
\cite[(21.8)]{YinDec}, domination by a multiple of
$(\tr_\omega\alpha)^n$ gives $e_t^2\to0$. Convergence to zero
alone does not ensure integrability against $dt/t$.

The radial examples of Section~\ref{sec:models} explain the
restriction on the dimension. After division by $\lambda_{\rm tan}$,
their Ricci spectra tend to $(1,\ldots,1,0)$. For this limiting
spectrum only the last cofactor is nonzero, and
\[
 E_\eps=\frac{n-1}{n}\frac{\eps}{(1+\eps)^{n-1}}.
\]
Thus $E_\eps\,d\eps/\eps$ has finite mass precisely when $n\ge3$.
For a general spectrum we estimate the variance of the cofactors
in terms of the largest one and its derivative.

\Needspace{8\baselineskip}
\begin{lemma}\label{lem:cofactor}
At every point of $M$,
\begin{align}
 0\le F_\eps\le\Lambda^n,\qquad
 \lim_{\eps\downarrow0}F_\eps&=\det_\omega\alpha,\label{eq:Fbound}\\
 \int_0^\infty E_\eps\,\frac{d\eps}{\eps}
 &\le\frac2n\Lambda^n.\label{eq:Ebound}
\end{align}
\end{lemma}
\begin{proof}
Put $m=n-1\ge2$. The eigenvalues of $\alpha$ relative to $\eta_\eps$
are $d_i=x_i/(x_i+\eps)$. The cofactors $a_i=\prod_{j\ne i}d_j$
satisfy $0\le a_i\le a_n\le1$, and $f_\eps$ is their mean.
If $\Lambda=0$, at least two eigenvalues vanish and every $a_i$ is zero.
Suppose $\Lambda>0$. As $\eps\downarrow0$, we have $f_\eps\to1$
at a positive definite point and $P_\eps\to0$ at a degenerate point.
This gives the limit in \eqref{eq:Fbound} since $0\le f_\eps\le1$.

Put $s=x_n$ and $q=q(\eps)=a_n$. For each $1\le k\le m$, the
products of $k$ distinct entries of $x_1,\ldots,x_m$ have geometric
mean $\Lambda^k$. Their sum is therefore at least
$\binom{m}{k}\Lambda^k$. Comparing coefficients gives
$\prod_{i=1}^m(x_i+\eps)\ge(\Lambda+\eps)^m$, so
\begin{equation}\label{eq:Fa}
 q=\prod_{i=1}^m\frac{x_i}{x_i+\eps}
 \le\left(\frac{\Lambda}{\Lambda+\eps}\right)^m,\qquad
 P_\eps q=\Lambda^m(s+\eps).
\end{equation}
Since $s\le\Lambda$, we have $F_\eps\le P_\eps q^2\le\Lambda^n$.

To estimate the variance of the cofactors, write
\[
 w=\frac{\eps}{s+\eps},\qquad b_i=\frac{s}{x_i}\ (i\le m),
 \qquad b_n=1,\qquad \bar b=\frac1n\sum_{i=1}^n b_i.
\]
For $i\le m$ we have $a_i/q=d_n/d_i=1-w(1-b_i)$, also when $s=0$.
The last expression equals one for $i=n$. Subtracting the mean gives
$a_i-f_\eps=qw(b_i-\bar b)$, whence
\[
 \frac{E_\eps}{\eps}=\Lambda^m q w\sum_{i=1}^n(b_i-\bar b)^2 .
\]
Let $\sigma=\sum_{i=1}^m b_i$ and $\tau=\sum_{i=1}^m b_i^2$.
Since $0\le b_i\le1$, we have $\tau\le\sigma$ and $\tau\le\sigma^2$.
Thus
\[
 n\sum_{i=1}^n(b_i-\bar b)^2
 =m-2\sigma+n\tau-\sigma^2
 \le m-2\sigma+(n-1)\tau
 \le m+(n-3)\sigma .
\]
The term involving $\sigma$ is controlled by the logarithmic
derivative of $q$. Indeed, $s\le x_i$ gives
\[
 wb_i\le\frac{\eps}{x_i+\eps}\quad(i\le m),\qquad
 qw\sigma\le q\sum_{i=1}^m\frac{\eps}{x_i+\eps}=-\eps q'(\eps).
\]
As $n\ge3$ and $w\le1$, it follows that
\[
 \frac{E_\eps}{\eps}
 \le\frac{\Lambda^m}{n}\bigl(mq-(n-3)\eps q'\bigr).
\]
By \eqref{eq:Fa}, $\eps q$ tends to zero at both endpoints and
$\int_0^\infty q\,d\eps\le\Lambda/(m-1)$. Integration by parts now gives
\[
 \int_0^\infty E_\eps\,\frac{d\eps}{\eps}
 \le\frac{2(m-1)}{n}\Lambda^m\int_0^\infty q\,d\eps
 \le\frac2n\Lambda^n .\qedhere
\]
\end{proof}

The factor $2/n$ in \eqref{eq:Ebound} is an intermediate coefficient
in the integrated cofactor-error estimate. In the scale inequality
\eqref{eq:scale-integral}, it is combined with the projection factor
$(n-1)/n$ and the logarithmic scale interval
$(1/n-2\delta)\log R$. At the level of coefficients, this gives
\[
 c_n=\frac{1/n}{((n-1)/n)(2/n)}=\frac{n}{2(n-1)}
\]
in Proposition~\ref{prop:lower}. The radial models in Section~4 show that
the final universal coefficient in \eqref{eq:lower} can be no larger than
$2n$. Thus $2n$ is a model-based upper bound for the universal final
coefficient, whereas $n/[2(n-1)]$ is the coefficient proved here. A finer
spectral analysis of $(x_1,\ldots,x_n)$, together with the
$\eps$-integration, may sharpen the factor $2/n$ and consequently improve
$c_n$. Such a refinement could have further geometric applications, and we
leave it to interested readers.

In dimension two the spectrum $(s,0)$,
$s>0$, gives $\int_0^1 E_\eps\,d\eps/\eps=\tfrac12s^2\log(1+1/s)$,
so even a fixed upper cutoff does not give a uniform bound by $Cs^2$.

\subsection{The harmonic part on growing balls}
It remains to control the last term of \eqref{eq:two-costs}. The
harmonic function $h_{\eps,R}$ is defined using $\eta_\eps$, for
which we have no uniform Ricci lower bound. We transfer its energy
estimate to $g$ before comparing averages on nested balls.
Write $L(R)=\int_{B_R}\Lambda^n\,\dV_g$. All balls are taken in
$g$, and norms and pairings of differentials use the dual of the
indicated metric.

\Needspace{6\baselineskip}
\begin{lemma}\label{lem:localharm}
For every open $U\Subset M$ there is a constant $C_U$ such that,
for all sufficiently large $R$ and all $0<\eps\le1$,
\begin{equation}\label{eq:localharm}
 \int_U h_{\eps,R}^2\,d\mu_{\eta_\eps}
 \le C_U\eps^{-n}R^{-1}L(R).
\end{equation}
The constant may depend on $g$, $o$ and $\alpha$.
\end{lemma}
\begin{proof}
Write $\eta=\eta_\eps$ and $h=h_{\eps,R}$. By orthogonal projection
and \eqref{eq:Fbound},
\[
 \int_{B_R}h^2\,d\mu_\eta\le\int_{B_R}f_\eps^2\,d\mu_\eta
 =\int_{B_R}F_\eps\,\dV_g\le L(R).
\]
Take a Lipschitz cutoff $\zeta$ compactly supported in $B_R$, equal
to one on $B_{R/2}$, with $|d\zeta|_g\le C/R$. Testing the
$\eta$-harmonic equation against $\zeta^2h$ gives
\[
 \int_{B_R}\zeta^2|dh|_\eta^2\,d\mu_\eta
 =-2\int_{B_R}\zeta h\langle dh,d\zeta\rangle_\eta\,d\mu_\eta .
\]
Cauchy--Schwarz and $|d\zeta|_\eta^2\le\eps^{-1}|d\zeta|_g^2$
therefore give
\[
 \int_{B_{R/2}}|dh|_\eta^2\,d\mu_\eta
 \le4\int_{B_R}h^2|d\zeta|_\eta^2\,d\mu_\eta
 \le\frac{C}{\eps R^2}L(R).
\]
To return to $g$, choose a $g$-unitary frame diagonalizing $\alpha$.
In the $i$th complex line the inverse metric contributes a factor
$(x_i+\eps)^{-1}$ and the volume measure contributes $P_\eps$.
Their product is $\prod_{j\ne i}(x_j+\eps)\ge\eps^{n-1}$.
Together with $P_\eps\ge\eps^n$, this yields
\begin{equation}\label{eq:originalenergy}
 \int_{B_{R/2}}|dh|_g^2\,\dV_g\le C\eps^{-n}R^{-2}L(R),
 \qquad
 \int_{B_R}h^2\,\dV_g\le\eps^{-n}L(R).
\end{equation}

We now use volume comparison and the Poincar{\'e} inequality only for $g$.
If $z$ lies at distance $t\ge2$ along a ray from $o$, then
$B_1\subset B(z,t+1)\setminus B(z,t-1)$. By Bishop--Gromov,
\[
 V(1)\le\left(1-\left(\frac{t-1}{t+1}\right)^{2n}\right)
 \Vol_g B(z,t+1)\le C_n V(2t+1)/t .
\]
We conclude that $V(s)\ge c s$ for $s\ge1$, with $c>0$ depending
on $g$ and $o$.

The $L^2$ bound in \eqref{eq:originalenergy} controls the average
of $h$ on a ball of radius comparable to $R$. We use the gradient
bound to compare it with the average on a fixed ball containing $U$.
Fix $s_0\ge1$ with $U\subset B_{s_0}$ and put
$h_s=V(s)^{-1}\int_{B_s}h\,\dV_g$. For $s\ge s_0$ and $2s\le R/2$, the
ball Poincar{\'e} inequality \cite[Theorem~2.3, (11)]{r20} and
\eqref{eq:originalenergy} give
\begin{align*}
 |h_s-h_{2s}|
 &\le V(s)^{-1/2}\|h-h_{2s}\|_{L^2(B_{2s},g)}\\
 &\le \frac{C s}{\sqrt{V(s)}}\,\|dh\|_{L^2(B_{2s},g)}
 \le C\sqrt{s}\,\eps^{-n/2}R^{-1}\sqrt{L(R)} .
\end{align*}
Set $s_j=2^js_0$ and stop at $J$ with $R/16\le s_J\le R/8$.
Since $V(s_J)\ge c s_J$, the second estimate of \eqref{eq:originalenergy}
gives
\[
 |h_{s_J}|\le V(s_J)^{-1/2}\|h\|_{L^2(B_R,g)}
 \le C\eps^{-n/2}R^{-1/2}\sqrt{L(R)} .
\]
Summing the bounds for $|h_{s_j}-h_{s_{j+1}}|$ and using
$\sum_{j<J}\sqrt{s_j}\le C\sqrt R$ gives the same bound for
$|h_{s_0}|$. By Poincar{\'e} on $B_{s_0}$ and \eqref{eq:originalenergy},
\[
 \int_{B_{s_0}} h^2\,\dV_g
 =\int_{B_{s_0}}|h-h_{s_0}|^2\,\dV_g+V(s_0)|h_{s_0}|^2
 \le C_U\eps^{-n}(R^{-2}+R^{-1})L(R).
\]
Since $P_\eps\le P_1$ is bounded on $U$, this proves \eqref{eq:localharm}.
\end{proof}

\begin{proof}[Proof of Proposition~\ref{prop:lower} for $n\ge3$]
Let $\ell=\liminf_{R\to\infty}L(R)/\log R$. We may assume
$\ell<\infty$ and take a sequence $R\to\infty$ along which
$L(R)/\log R\to\ell$.

Fix an open set $U\Subset M$ and write $m_U=\int_U\alpha^n/n!$.
For $0<\delta<1/(2n)$ consider the interval
\[
                   I_R=[R^{-1/n+\delta},R^{-\delta}] .
\]
The upper endpoint tends to zero. By \eqref{eq:Fbound} and
dominated convergence, $\int_U F_\eps\,\dV_g\to m_U$ as
$\eps\downarrow0$. Hence
\[
 a_R:=\sup_{0<\eps\le R^{-\delta}}
 \left|\left(\int_U F_\eps\,\dV_g\right)^{1/2}
                  -\sqrt{m_U}\right|\longrightarrow0 .
\]
At the lower endpoint the factor $\eps^{-n}R^{-1}$ in
Lemma~\ref{lem:localharm} is $R^{-n\delta}$. Thus for every
$\eps\in I_R$,
\[
 \|h_{\eps,R}\|_{L^2(U,d\mu_{\eta_\eps})}
 \le b_R:=\big(C_U R^{-n\delta}L(R)\big)^{1/2}\longrightarrow0 .
\]
It follows from \eqref{eq:two-costs}, with $e_R=a_R+b_R$, that
\[
 (\sqrt{m_U}-e_R)_+^2
 \le\frac{n-1}{n}\int_{B_R}E_\eps\,\dV_g
 \qquad(\eps\in I_R).
\]
Only the explicit nonnegative density $E_\eps$ still depends on
$\eps$. Integrating in $d\eps/\eps$ and using Tonelli's theorem
and \eqref{eq:Ebound}, we obtain
\begin{equation}\label{eq:scale-integral}
 \begin{aligned}
 (\sqrt{m_U}-e_R)_+^2\left(\frac1n-2\delta\right)\log R
 &\le\frac{n-1}{n}\int_{B_R}\int_{I_R}
                    E_\eps\,\frac{d\eps}{\eps}\,\dV_g\\
 &\le\frac{2(n-1)}{n^2}\,L(R).
 \end{aligned}
\end{equation}
Divide by $\log R$, pass to the limit along the chosen sequence
and let $\delta\downarrow0$. We obtain $\ell\ge n m_U/[2(n-1)]$.
Exhausting $M$ by such sets $U$ proves \eqref{eq:lower}, including
the case $\int_M\alpha^n=\infty$.
\end{proof}

\subsection{Quadratic decay and volume growth}
If $\Lambda_\alpha=O(r^{-2})$, the left side of \eqref{eq:lower}
is controlled by the logarithmic growth of
$\int_{B_R\setminus B_1} r^{-2n}\,\dV_g$. Its leading coefficient
is determined by the asymptotic volume ratio.

\begin{corollary}\label{cor:decay}
Let $M$ and $\alpha$ be as in Proposition~\ref{prop:lower}. If
$A_\alpha:=\limsup_{x\to\infty}r(x)^2\Lambda_\alpha(x)$ is finite, then
\begin{equation}\label{eq:mass-avr}
 c_n\int_M\frac{\alpha^n}{n!}
 \le 2n\omega_{2n}\AVR(g)\,A_\alpha^n .
\end{equation}
In particular, the top integral is finite. If $\alpha$ is positive
definite somewhere, then $\AVR(g)>0$ and $A_\alpha>0$.
\end{corollary}
\begin{proof}
Fix $\delta>0$ and choose $T>1$ so that
$\Lambda_\alpha\le(A_\alpha+\delta)r^{-2}$ for $r\ge T$.
Integration by parts gives
\[
 \int_{B_R\setminus B_T}r^{-2n}\,\dV_g
 =\frac{V(R)}{R^{2n}}-\frac{V(T)}{T^{2n}}
   +2n\int_T^R\frac{V(t)}{t^{2n}}\,\frac{dt}{t}.
\]
Since $V(t)/t^{2n}\to\omega_{2n}\AVR(g)$, division by $\log R$
gives the limit $2n\omega_{2n}\AVR(g)$. The contribution of $B_T$
to the quotient in \eqref{eq:lower} tends to zero.
Apply \eqref{eq:lower} and let $\delta\downarrow0$.
\end{proof}

For $p=\epsilon=1$, Ni--Shi--Tam \cite[Theorem~5.3]{r25} obtained
Euclidean volume growth under $\Bisec\ge0$, positivity at a point
and quadratic decay of both $\tr_\omega\alpha$ and its ball averages.
Since $\Lambda_\alpha\le\tr_\omega\alpha$, \eqref{eq:mass-avr}
gives this volume conclusion under $\Ric_g\ge0$ without the average
bound. With the same two decay assumptions and $\Bisec\ge0$, they
also proved vanishing under $x_n\ge c\tr_\omega\alpha$ on $M$ for
some $c>0$ \cite[Theorem~5.4(i)]{r25}. Under $\Ric_g\ge0$ and
$A_\alpha<\infty$, we can recover this conclusion by applying
Corollary~\ref{cor:vanish} with $\kappa=c$. It gives $x_n\equiv0$
on $M$, so the global pinching forces $\alpha\equiv0$.

\section{Compactly supported forms and the top Ricci integral}\label{sec:top}

For a positive nonincreasing divergent weight, Corollary~\ref{cor:vanish}
leaves us with a compactly supported Ricci form whenever the top
integral is finite. Its determinant vanishes everywhere. To detect
the remaining eigenvalues we solve a Poisson equation with the
trace as source. The gradient of the solution will control both
the rank of the form and the volume growth of the manifold.

\subsection{A global potential with a gradient estimate}
Let $\alpha$ be as in Theorem~\ref{thm:support}. To see the
rank restriction, one can apply Dingoyan's $L^2$ Hodge index lemma
\cite[Lemma~3.1.1(2)]{r8}. Indeed, the linear lower bound for $V(R)$ in the proof of
Lemma~\ref{lem:localharm} gives infinite volume. Since
$\int_M\alpha^2\wedge\omega^{n-2}\ge0$, the lemma gives
$\alpha=d\beta$. Since $\beta\wedge\alpha\wedge\omega^{n-2}$ has
compact support, Stokes' theorem forces this integral to vanish.
Semipositivity gives $\rank_{\CC}\alpha\le1$.

For the volume bound we need quantitative information on a
potential. We begin with the trace equation on a Riemannian manifold.

\begin{lemma}\label{lem:grad}
Let $(M^d,g)$ be a complete connected noncompact Riemannian manifold
of real dimension $d\ge2$ with $\Ric_g\ge0$. For $0\le f\in C^\infty_c(M)$
there is a smooth solution of $\Delta u=f$ satisfying
\begin{equation}\label{eq:potential-grad}
 |\nabla u|(x)\le C_d\left(\int_M f\,\dV_g\right)\frac{r(x)}{V(r(x))}
 \qquad\text{for all sufficiently large }r(x).
\end{equation}
\end{lemma}

\begin{proof}
We use a Dirichlet exhaustion so that the argument also applies to
parabolic manifolds. Choose smooth relatively compact domains $\Omega_j$
exhausting $M$ and containing $\supp f$ and $o$. Solve $\Delta u_j=f$
in $\Omega_j$ with zero boundary values. Put $F_0=\int_M f\,\dV_g$.
For $a<b$, let $T(t)=\min\{(t-a)_+,b-a\}$.
Testing with $T(u_j)-T(0)$, which has zero boundary trace, gives
\begin{equation}\label{eq:potential-band}
 \int_{\{a<u_j<b\}}|\nabla u_j|^2\,\dV_g
 =\int_{\Omega_j}\big(T(0)-T(u_j)\big) f\,\dV_g
 \le (b-a)F_0 .
\end{equation}
A related truncation controls the Dirichlet integral in Yin's Neumann
resolvent argument on an end \cite[Section~21.3]{YinDec}. Here we use
\eqref{eq:potential-band} to estimate the gradient pointwise.

Suppose $B(x,2s)\Subset\Omega_j\setminus\supp f$. Put $G=|\nabla u_j|$
and maximize $(s-d_g(x,z))^{d-1}G(z)$ on $\overline{B(x,s)}$.
We may assume the maximum is positive. Let $z_0$ be a maximizing point,
\mbox{$\delta=s-d_g(x,z_0)$}, and $G_0=G(z_0)$.
On $D=B(z_0,\delta/2)$ we have $G\le2^{d-1}G_0$.
Integration along radial segments from $z_0$ bounds the oscillation of
$u_j$ on $D$ by $C_d\delta G_0$. Since $B(x,s)\subset B(z_0,2s)$,
Bishop--Gromov comparison gives
$\Vol D\ge(\delta/(4s))^d\Vol B(x,s)$.

Since $G_0>0$, the harmonic function $u_j$ is nonconstant on $D$.
For $a=\inf_Du_j$, $b=\sup_Du_j$, the strong maximum principle gives
$D\subset\{a<u_j<b\}$. By Bochner's formula $G^2$ is subharmonic on
$D$. Apply the Li--Schoen mean value inequality
\cite[Theorem~2.1]{r13} to $G^2$ with
$p=1$, $\tau=1/4$, then use \eqref{eq:potential-band} on this band.
We obtain
\[
 G_0^2\le\frac{C_d}{\Vol D}\int_D G^2\,\dV_g
       \le\frac{C_d F_0\delta G_0}{(\delta/s)^d\Vol B(x,s)}.
\]
The oscillation contributes one power of $\delta$ and the reciprocal
volume contributes $\delta^{-d}$. The exponent $d-1$ in the
maximized quantity thus gives
\[
 G(x)\le(\delta/s)^{d-1}G_0
      \le C_d F_0 s/\Vol B(x,s).
\]
Take $s=r(x)/4$. Since $B_{r(x)}\subset B(x,2r(x))$, volume comparison
gives \eqref{eq:potential-grad} for $u_j$ whenever $r(x)$ is large
and $B(x,r(x)/2)\Subset\Omega_j$.

Fix a smooth relatively compact domain $D$ containing $\supp f$, $o$
and a prescribed closed ball about $o$, with $\partial D$ in this
exterior region. Choose $j_0$ so large that for all $j\ge j_0$ the
domain $\Omega_j$ contains $\overline D$ and the boundary estimate
holds on $\partial D$. The difference $u_j-u_{j_0}$ is harmonic in
$D$. By Bochner's formula $|\nabla(u_j-u_{j_0})|^2$ is subharmonic,
so the boundary estimate gives a uniform bound for $|\nabla u_j|$
on $D$. Integrating along minimizing geodesics bounds $u_j-u_j(o)$
on the prescribed ball. By interior elliptic estimates, a diagonal
subsequence of $u_j-u_j(o)$ converges in $C^\infty_{\rm loc}(M)$ to
a solution $u$ with the asserted gradient bound.
\end{proof}

Returning to the K{\"a}hler setting, we use $\Delta=2\tr_\omega\ddc$.

\begin{lemma}\label{lem:potential}
Under the hypotheses of Theorem~\ref{thm:support}, let $u$ be a
solution given by Lemma~\ref{lem:grad} for $f=2\tr_\omega\alpha$.
Then $\ddc u=\alpha$ and $\rank_{\CC}\alpha\le1$ everywhere.
\end{lemma}

\begin{proof}
The form $\zeta=\alpha-\ddc u$ is closed and primitive since
$\tr_\omega\zeta=0$. If $b_i$ are its eigenvalues, the coefficient
of $\zeta^2\wedge\omega^{n-2}/(n-2)!$ relative to $\dV_g$ is
$2\sum_{i<j}b_ib_j=(\sum_i b_i)^2-\sum_i b_i^2=-|\zeta|_\omega^2$.
Hence
\[
 (\alpha^2-\zeta^2)\wedge\frac{\omega^{n-2}}{(n-2)!}
 =\alpha^2\wedge\frac{\omega^{n-2}}{(n-2)!}+|\zeta|^2\,\dV_g .
\]
Both terms on the right are nonnegative. On the left,
$\alpha^2-\zeta^2=d(\dc u\wedge(\alpha+\zeta))$.
Choose a Lipschitz cutoff $0\le\xi\le1$ equal to one on $B_R$,
supported in $B_{2R}$, with $|\nabla\xi|\le C/R$. For large $R$,
$\alpha$ vanishes on $D_R=B_{2R}\setminus B_R$. Multiplication by
$\xi^2$ and integration by parts give
\[
 \begin{aligned}
 \int_M \xi^2\alpha^2\wedge\frac{\omega^{n-2}}{(n-2)!}
 +\int_M \xi^2|\zeta|^2\,\dV_g
 &\le \frac C R\int_{D_R}\xi|\zeta|\,|\nabla u|\,\dV_g \\
 &\le \frac12\int_M \xi^2|\zeta|^2\,\dV_g
      +\frac{C}{R^2}\int_{D_R}|\nabla u|^2\,\dV_g .
 \end{aligned}
\]
On $D_R$, \eqref{eq:potential-grad} gives
$|\nabla u|\le CR/V(R)$. The last term is therefore at most
$CV(2R)/V(R)^2\le C'/V(R)$ by volume doubling. This tends to zero
by the same linear lower bound for $V(R)$. Absorbing the first term
on the right and letting $R\to\infty$ yields $\zeta=0$ and
$\alpha^2\wedge\omega^{n-2}=0$. By semipositivity every pairwise product
of eigenvalues of $\alpha$ must vanish. Compare the $L^2$ Hodge index
argument in \cite[Lemma~3.1.1(2)]{r8}.
\end{proof}

\subsection{The quadratic upper bound}
On a unit speed minimizing geodesic $\gamma$ from $o$,
\eqref{eq:potential-grad} gives only
\[
 |u(\gamma(R))-u(\gamma(R_1))|\le C\int_{R_1}^R\frac{t}{V(t)}\,dt
\]
for $R>R_1$ large. The integral includes the contribution from
radii near $R_1$ even when $R^2/V(R)$ tends to zero. To bound
$R^2/V(R)$ from below we need an estimate at the outer radius.
Outside $\supp\alpha$ the function $u$ is pluriharmonic. This permits
us to replace $u$ by $e^{mu}$ while keeping its squared gradient
subharmonic. Choosing $m$ large will force the gradient maximum
on each large annulus to occur at its outer boundary.

\begin{proof}[Proof of Theorem~\ref{thm:support}]
Let $u$ be as in Lemma~\ref{lem:potential}, which gives the rank
bound. Choose $R_1$ with $\supp\alpha\Subset B_{R_1}$ and put
$F_0=2\int_M\tr_\omega\alpha\,\dV_g>0$.
For $m>0$ put $W=e^{mu}$ and $W_R=\max_{\overline{B_R}}W$.
On $\{r>R_1\}$ the function $|\nabla W|^2$ is subharmonic.
Indeed, locally $u=\operatorname{Re}F$ for a holomorphic function $F$.
Write $F=u+\ii v$. We have
\[
 \nabla\operatorname{Re}(e^{mF})
   =me^{mu}\big(\cos(mv)\nabla u-\sin(mv)\nabla v\big).
\]
Since $\nabla v=J\nabla u$, the two gradients on the right are
orthogonal and have the same length. Hence
\[
 |\nabla W|^2=m^2e^{2mu}|\nabla u|^2
 =|\nabla\operatorname{Re}(e^{mF})|^2 .
\]
Bochner's formula applied to the harmonic function
$\operatorname{Re}(e^{mF})$ proves the assertion even at critical points.

Write $a=\max_{\overline{B_{R_1}}}u$.
Since $\Delta u\ge0$ and $\Delta u\not\equiv0$, the strong maximum
principle precludes a global maximum. Choose a smooth path from $o$
to a point where $u>a$. On the portion after its last crossing of
the level $a$, there is a point $p$ with $|\nabla u|(p)>0$.
Because $u(p)>a$, we can fix $m$ so large that
$e^{m(u(p)-a)}|\nabla u|(p)>\max_{\partial B_{R_1}}|\nabla u|$.
Thus
\[
 |\nabla W|(p)>\max_{\partial B_{R_1}}|\nabla W| .
\]
For large $R>r(p)$, apply the maximum principle to each component of
$\{R_1<r<R\}$. Its boundary is contained in the two distance spheres,
so no regularity of the spheres is needed. By the choice of $m$
and \eqref{eq:potential-grad},
\begin{equation}\label{eq:potential-outer}
 \max_{\{R_1\le r\le R\}}|\nabla W|
 =\max_{\partial B_R}|\nabla W|
 \le C_n m F_0 W_R\frac{R}{V(R)} .
\end{equation}
Take a minimizing geodesic from $o$ to a point of $\partial B_R$
where $W=W_R$, which exists by the maximum principle for $u$.
Integrating \eqref{eq:potential-outer} along the segment between radii
$R_1$ and $R$, and using $W_R\ge W(p)>W_{R_1}$, we obtain
\[
 0<1-\frac{W_{R_1}}{W(p)}
 \le\frac{W_R-W_{R_1}}{W_R}
 \le C_n m F_0\frac{R^2}{V(R)} .
\]
The left side is independent of $R$, proving $V(R)=O(R^2)$.
\end{proof}

The product in Example~\ref{ex:characters} realizes the quadratic growth
rate and has Ricci rank one wherever its Ricci form is nonzero.

\begin{proof}[Completion of the proof of Theorem~\ref{thm:criterion}]
Let $\kappa$ be positive and nonincreasing, with $I(\kappa)=\infty$.
Suppose $\Ric\ge0$ and $\int_M\rho^n<\infty$.
By Corollary~\ref{cor:vanish} applied to $\rho$, condition
\eqref{eq:pin} gives $\rho=0$ on $\{r\ge R_0\}$.
If $\rho\not\equiv0$, its support is compact, so
Theorem~\ref{thm:support} gives $\rank_{\CC}\Ric\le1$ and
$V(R)=O(R^2)$. Together with the examples in the convergent case,
this proves the criterion.
\end{proof}

Suppose only that $\Ric\ge0$ and $\rho$ is nonzero and compactly
supported. Then $\int_{B_R}S\,\dV_g=\int_M S\,\dV_g>0$ for all
sufficiently large $R$. The volume bound in Theorem~\ref{thm:support}
gives \eqref{eq:gap}, proving the vanishing assertion in
\cite[Conjecture~2]{r16} for compactly supported Ricci curvature.
Ni \cite[Theorem~3.6]{r22} proved parabolicity under nonnegative
Ricci curvature, positive definite Ricci curvature somewhere and
finite total scalar curvature. Here the rank bound excludes positive
definiteness at every point since $n\ge2$.

\smallskip
\noindent\emph{Constant exterior pinching.}
Suppose $\Ric\ge0$ and $\kappa\equiv c>0$ in \eqref{eq:pin}.
Choose a relatively compact smooth domain containing $\overline{B_{R_0}}$.
Its boundary has finitely many components, and the exterior collar
of each lies in a single component of the complement of the closed
domain. Every component of the complement meets such a collar, so
there are only finitely many. On each unbounded component the intrinsic
diameter is infinite and the missing boundary in the metric completion
has a compact collar neighborhood. Since
$\Ric\ge(c/(2n))\Scal_g\,g\ge0$, Yin \cite[Theorem~D(1)]{YinDec}
gives Ricci flatness there. The bounded components have compact
closures, so $\rho$ has compact support. If $\rho\not\equiv0$,
Theorem~\ref{thm:support} gives $\rank_\CC\Ric\le1$ and $V(R)=O(R^2)$.
In either case $\lambda_{\min}=0$ everywhere. Thus \eqref{eq:pin} gives $\Ric=0$
on the original region $\{r\ge R_0\}$, without an a priori bound
on the top integral.

\subsection{Quadratic decay or Euclidean volume growth}
For a positive nonincreasing weight tending to zero with $I(\kappa)=\infty$,
Theorem~\ref{thm:criterion} reduces exterior vanishing to finiteness
of the top Ricci integral. If $\Ric\ge0$ and
$|\Ric|=O(r^{-2})$, Corollary~\ref{cor:decay} already gives finiteness.
While \eqref{eq:mass-avr} bounds the integral by a multiple of
$\AVR(g)$, the radial comparison in Section~\ref{sec:radial} gives a
complementary bound proportional to $1-\AVR(g)$.

The pointwise bound $O(r^{-2n})$ for the determinant is borderline.
We use the decay for just $n-1$ eigenvalues and integrate the last
one by Proposition~\ref{prop:radial}. The quantities
$A=\|r^2\lambda_{\max}\|_\infty$ and $B=\|r^2\lambda_{\min}\|_\infty$
are finite. Since $0\le\lambda_{\min}\le\Ric(\nabla r,\nabla r)$
almost everywhere, \eqref{eq:radInf} in real dimension $2n$ gives
\begin{equation}\label{eq:top-decay}
 \int_M\frac{\rho^n}{n!}
 \le\int_M\lambda_{\min}\lambda_{\max}^{n-1}\,\dV_g
 \le A^{n-1}\int_M r^{2-2n}\lambda_{\min}\,\dV_g
 \le A^{n-1}(2+B\log 2)D_o .
\end{equation}

Under Euclidean volume growth a theorem of Dai--Liu dispenses with
curvature decay. The quadratic volume bound then excludes a nonzero
compactly supported Ricci form.

\begin{corollary}\label{cor:dl}
Suppose $\Ric\ge0$ and $\AVR(g)>0$. If \eqref{eq:pin} holds for a
positive nonincreasing weight with $I(\kappa)=\infty$, then $g$ is
Ricci-flat. For every positive nonincreasing weight with
$I(\kappa)<\infty$ and every $v\in(0,1)$ there is a complete
K{\"a}hler metric on $\CC^n$ with $\AVR(g)=v$ and $\Bisec>0$ satisfying
\eqref{eq:pin} for some $R_0$.
\end{corollary}
\begin{proof}
Choose $0<\nu\le\AVR(g)$. The hypotheses in
\cite[(20.1)]{DaiLiu} hold, so \cite[Theorem~24.1]{DaiLiu} gives
$\int_M\rho^n<\infty$. If the Ricci tensor were nonzero,
Theorem~\ref{thm:criterion}\textup{(i)} would imply $V(R)=O(R^2)$,
contrary to $V(R)\sim\AVR(g)\omega_{2n}R^{2n}$ and $n\ge2$.
The examples are those of Theorem~\ref{thm:criterion}\textup{(ii)}.
\end{proof}

\subsection{Nonnegative holomorphic bisectional curvature}
Datar--Pingali--Seshadri \cite[\S2]{r5} construct a Lipschitz
plurisubharmonic weight of finite Monge--Amp{\`e}re mass under $\Bisec>0$.
Yin \cite[\S\S3--4]{r35} constructs such a weight under $\Bisec\ge0$
and uniform Ricci pinching. Both constructions use Bellman equations.
On the factors of the universal cover, the second variation of
length allows us to obtain the weight by taking an envelope.

\Needspace{6\baselineskip}
\begin{proposition}\label{prop:finite}
Let $(M^n,g)$ be a complete connected noncompact K{\"a}hler manifold with
nonnegative holomorphic bisectional curvature. Then
$\int_M\rho^n<\infty$.
\end{proposition}

\begin{proof}
If $\rho$ is nowhere positive definite, then $\rho^n\equiv0$.
Otherwise lift a point of positive definite Ricci curvature to
the universal cover $\widetilde M$. By the de Rham theorem
\cite[Theorem~4.76]{Ballmann}, a parallel complex subbundle and
its orthogonal complement give a holomorphic isometric splitting,
since $J$ is parallel. Split successively until no factor admits a
proper nonzero parallel complex subbundle. A parallel Levi kernel on any one of these factors must therefore
be zero or the whole holomorphic tangent bundle.

Write $X_i$ for the factors, $m_i=\dim_{\CC}X_i$, and $\pi_i$ for
the projections. Each $X_i$ has positive definite Ricci curvature
at the projection of the lifted point. Since the Ricci form of the
cover is $\widetilde\rho=\sum_i\pi_i^*\rho_i$,
\[
 \int_M\frac{\rho^n}{n!}
 \le\int_{\widetilde M}\frac{\widetilde\rho^n}{n!}
 =\prod_i\int_{X_i}\frac{\rho_i^{m_i}}{m_i!}.
\]
The inequality follows from nonnegativity even for an infinite
covering. The equality follows by expanding the top power and
applying Tonelli's theorem. Compact factors have finite integrals,
as do noncompact curves by the Cohn--Vossen inequality
\cite[Proposition~1.1]{r14}.

Let $X$ be a remaining factor of complex dimension $m\ge2$, with
Ricci form $\rho_X$.
We use its metric $g_X$ and write $\mathcal L$ for the Levi matrix
in the normalization of \cite{r35}. For a real unit vector $E$,
\[
 \mathcal L u(E,E)=\tfrac14\big(\nabla^2u(E,E)+\nabla^2u(JE,JE)\big),
 \qquad \tr\mathcal L u=\tfrac14\Delta u.
\]
By Ni--Tam \cite[Theorem~4.2(i)]{r26}, $X$ admits a smooth strictly
plurisubharmonic function $u_0$ with bounded gradient. Indeed, $X$
is simply connected and the compact factor in their theorem must be
a point. Fix $o\in X$ and normalize $u_0(o)=0$, $|\nabla u_0|\le1/2$.
Scaling a nonzero nonnegative smooth bump supported in a ball of
positive Ricci curvature gives $h\in C_c^\infty(X)$ with
\begin{equation}\label{eq:envelope-source}
 0\le h\le\tr\mathcal L u_0,\qquad
 4|\nabla h|g_X\le\Ric_X,\qquad h\not\equiv0.
\end{equation}

\smallskip\noindent\emph{The envelope.}
We seek a plurisubharmonic weight with Monge--Amp{\`e}re measure
supported in $\supp h$. A lower bound $h$ for the trace of its
Levi form will rule out pluriharmonicity.
For $R>0$ set
\[
 F_R(x)=\tfrac12\max\{R,d(o,x)\},\qquad
 U_R(x)=\sup_{w\in\mathcal A_R}w(x),
\]
where $\mathcal A_R$ consists of the continuous functions $w\le F_R$
such that every $C^2$ function $\phi$ touching $w$ from above satisfies
\begin{equation}\label{eq:envelope-tests}
 \mathcal L\phi\ge0,\qquad \tr\mathcal L\phi\ge h
 \quad\text{at the point of contact}.
\end{equation}
The first inequality characterizes plurisubharmonicity
\cite[Proposition~1.3]{r9}. The family contains $u_0$.
We impose no gradient bound on the competitors. This will allow
local plurisubharmonic replacements where $h=0$ and $F_R$ is
constant. The Lipschitz bound for the envelope follows from the
slope of $F_R$ and a comparison along minimizing geodesics.

For $w\in\mathcal A_R$ put
\[
             \widehat w(x)=\sup_{y\in X}\{w(y)-d(x,y)\}.
\]
Since $w(y)-d(x,y)\le F_R(x)-d(x,y)/2$, completeness gives a
maximizer. We have $w\le\widehat w\le F_R$ and $\widehat w$ is
$1$-Lipschitz. We claim that $\widehat w$ still satisfies
\eqref{eq:envelope-tests}.

Cheng--Xu \cite[(1.3), Theorem~2.1 and Lemma~2.5]{CX} transfer
upper tests in a sup-convolution with quadratic cost to study
complex Hessian constraints. For the distance cost, Mondino--Semola
\cite[Corollary~4.10]{MS} prove that inf-convolution preserves a
constant Laplacian upper bound under their hypotheses. Here we need
to retain the lower bound $h$ as the point of contact changes.

Suppose $\phi$ touches $\widehat w$ from above at $x$, and let $y$
attain the supremum. If $y=x$, then $\phi$ touches $w$ from above
there. Otherwise let $\gamma:[0,l]\to X$ be a unit speed minimizing
geodesic from $x$ to $y$. Write $P_s:T_yX\to T_{\gamma(s)}X$ for
parallel transport. For $z$ near $y$ put
\[
 c_z(s)=\exp_{\gamma(s)}(P_s\exp_y^{-1}z),\qquad
 A(z)=c_z(0),\qquad D(z)=\operatorname{Length}(c_z).
\]
Since $c_y=\gamma$ has nonzero speed, $D$ is smooth near $y$
even if $y$ is a cut point of $x$. As
\[
 w(z)\le\widehat w(A(z))+d(A(z),z)\le \phi(A(z))+D(z)
\]
with equality at $y$, the function $\psi=\phi\circ A+D$ touches $w$
from above at $y$.

The map $A$ need not be holomorphic. What matters here is that
$dA_y=P_0$ commutes with $J$ and $A(\exp_y(tE))=\exp_x(tP_0E)$.
Thus both endpoint curves are geodesics and the variation field
$E_s=P_sE$ is parallel.
The second variation of length therefore gives
\[
 \nabla^2\psi(E,E)=\nabla^2\phi(P_0E,P_0E)
       -\int_0^l\Rm(E_s,\dot\gamma,\dot\gamma,E_s)\,ds .
\]
On adding the formula for $JE$, the sum of the curvature integrands
is $\Rm(E_s,JE_s,J\dot\gamma,\dot\gamma)\ge0$ by the K{\"a}hler
symmetries and nonnegative bisectional curvature. Compare the variation
with one endpoint fixed in Wu \cite[pp.~69--71]{Wu}.
Thus $0\le\mathcal L\psi\le P_0^*(\mathcal L\phi)P_0$.
Taking the trace before discarding the curvature term gives
\[
 \tr\mathcal L\phi
 =\tr\mathcal L\psi+\tfrac14\int_0^l\Ric_X(\dot\gamma,\dot\gamma)\,ds
 \ge h(y)+|h(x)-h(y)|\ge h(x)
\]
by \eqref{eq:envelope-source}. This proves the claim and explains
the choice of cost. Since the first variation of length vanishes,
a smooth increasing cost $c(D)$ would multiply the Ricci integral
by $c'(l)$. With the distance itself we retain the full integral.

Since $w\le\widehat w\in\mathcal A_R$, the envelope
$U_R=\sup_{w\in\mathcal A_R}\widehat w$ is $1$-Lipschitz. Both inequalities in \eqref{eq:envelope-tests} pass
to $U_R$. Indeed, make an upper contact strict by adding $|z|^4$
in centered coordinates and take maxima of $w_j-\phi$ for
functions $w_j$ approaching the supremum at the center. On a small closed ball the maximizing points
converge to the center by strict contact. Translating the test
by a constant at each such point and passing to the limit gives
\eqref{eq:envelope-tests}. Thus $U_R\in\mathcal A_R$.

\smallskip\noindent\emph{The support of the Monge--Amp{\`e}re measure.}
Along a sequence $R\to\infty$, the functions $U_R-U_R(o)$ converge
locally uniformly to a $1$-Lipschitz function $v$. The same contact
argument gives \eqref{eq:envelope-tests} for $v$. In particular,
$v$ is plurisubharmonic and cannot be pluriharmonic since $h$ is
positive somewhere.

Let $D\Subset X\setminus\supp h$ be a coordinate ball. The
Bremermann envelope $q$ on $D$ with boundary values $v$ is continuous
on $\overline D$, dominates $v$ and satisfies $(\ddc q)^m=0$
by Bedford--Taylor \cite[\S9]{BT}.
For $\eta>0$ and $R$ sufficiently large along the sequence,
$\overline D\subset B_R(o)$ and $q-\eta+U_R(o)<U_R$ on $\partial D$.
The maximum principle gives $q-\eta+U_R(o)\le R/2$ throughout $D$.
Replacing $U_R$ in $D$ by its maximum with $q-\eta+U_R(o)$ therefore
respects the obstacle and preserves \eqref{eq:envelope-tests}, since
$h=0$ there. By maximality, $q-\eta\le U_R-U_R(o)$ on $D$. Passing
to the limit and then letting $\eta\downarrow0$ gives $v=q$.
Thus the locally finite measure $(\ddc v)^m$ is supported in the
compact set $\supp h$.

\smallskip
\noindent\emph{Heat regularization.}
We follow the proof of Yin's Proposition~4.1 in \cite{r35},
using the splitting above in place of his Lemma~2.1.
Let $P_t=e^{t\Delta}$ be the scalar heat semigroup on $X$.
The linear growth bound for $v$ allows us to apply
\cite[Lemma~1.4 and Theorem~3.1(i),(ii)]{r26}. For all sufficiently
small $t>0$, the scalar heat evolution $P_t v$ is smooth and
plurisubharmonic with parallel Levi kernel and $|\nabla P_t v|\le1$.
Moreover, $\|P_t v-v\|_\infty\le C\sqrt t$ by
\cite[(4.1)--(4.2)]{r35}. The choice of $X$ excludes a proper nonzero
kernel. A full kernel along a sequence $t_i\downarrow0$ would imply
$\ddc v=0$ in distributions, forcing $v$ to be pluriharmonic. Thus for some $T>0$ the functions
$\phi_j=P_{T/(j+1)}v$, $j\ge0$, are all strictly plurisubharmonic.
They have gradient bounded by one, converge locally uniformly to $v$,
and differ from $v$ by a uniformly bounded amount on $X$.
These are precisely the approximation conditions in \cite[(4.3)]{r35}.
Since $\int_X(\ddc v)^m<\infty$, we can now apply
\cite[Proposition~4.6]{r35} directly to obtain
$\int_X\rho_X^m<\infty$.
\end{proof}

\smallskip
\noindent\emph{Alternative constructions.}
The preceding proof uses the distance-envelope construction, whose
geodesic-variation estimate supplies the two contact inequalities in
\eqref{eq:envelope-tests}. Regularized Bellman equations are natural when
one wants to preserve more of the operator's fully nonlinear structure.
These two approaches are complementary, and the appropriate choice
depends on the operator and the geometric information one wants to retain.

\noindent\emph{A consequence for coverings.}
If $\Bisec\ge0$ and $\rho$ is positive definite somewhere, then
$\pi_1(M)$ is finite. Otherwise, a small evenly covered ball of positive
top Ricci integral would have infinitely many disjoint lifts of the same
positive integral, contradicting Proposition~\ref{prop:finite} on the
universal cover. This is the covering argument of Datar--Pingali--Seshadri~\cite[Theorem~1.2]{r5} for $\Bisec>0$.
Under the hypotheses here, A.~Wang \cite[Theorem~1.1(1)]{Wang}
has announced the stronger conclusion that $M$ is simply connected.

\section{Total scalar curvature and the global splitting}\label{sec:splitting}

Assume throughout this section that $\Bisec\ge0$. If $\rho\not\equiv0$ has
compact support, Theorem~\ref{thm:support} singles out a complex line at each
point where $\rho\ne0$, namely the image of the Ricci endomorphism.
Outside the support of $\rho$ this image is zero. We recover the line
there from a second semipositive form with parallel kernel.

\subsection{A criterion on dyadic annuli}
For $o\in M$ and $R>0$, write $A_o(R)=B(o,2R)\setminus B(o,R)$.
If $\rho$ has compact support, the integral of $S$ over $A_o(R)$
vanishes for all large $R$. It suffices for the splitting that this
integral be $o(R)$ along a sequence of radii tending to infinity.
No pinching or curvature upper bound is required.

\begin{theorem}[Annular criterion]\label{thm:annulus}
On a connected complete noncompact K{\"a}hler manifold of complex dimension
$n\ge2$ with $\Bisec\ge0$, the following conditions are equivalent.
\begin{enumerate}
\item For some $o\in M$, $\displaystyle\liminf_{R\to\infty}\frac1R\int_{A_o(R)}S\,\dV_g=0$.
\item For some $o\in M$, $\displaystyle\liminf_{R\to\infty}\frac1R\int_{B(o,R)}S\,\dV_g=0$.
\item $\displaystyle\int_M S\,\dV_g<\infty$.
\item Either $M$ is flat or it is holomorphically isometric to a quotient as in
\eqref{eq:quotient}, with the compact support requirement on $K$ omitted.
\end{enumerate}
In the nonflat case of \textup{(iv)}, $M$ is the total space of the unitary flat
holomorphic line bundle defined by $\chi$ over $B=E/\Gamma$. The zero section is
a compact flat totally geodesic complex submanifold. The Ricci tensor has
compact support if and only if $K$ does.
\end{theorem}

In particular, if \textup{(i)} holds at one center, both \textup{(i)} and
\textup{(ii)} hold at every center. The flat connection on the bundle comes from
the constant unitary transition maps. Each fiber carries the nonflat metric $h$.

\subsection{A parallel line across the zero set}
We seek a plurisubharmonic function $v$ with bounded gradient
whose Levi form is nowhere zero and has parallel kernel.
Pairing $\ddc v$ with $\rho$ and integrating by parts places one
derivative on the cutoff. This gives a factor of order $R^{-1}$ on
$A_o(R)$, precisely the scale in Theorem~\ref{thm:annulus}\textup{(i)}.
The same test works for any closed semipositive form satisfying the
corresponding trace bound. We choose $v$ to grow along every ray from
$o$, a property we will use to prove compactness of the base.

\Needspace{8\baselineskip}
\begin{lemma}\label{lem:line}
Suppose a smooth closed semipositive real $(1,1)$-form $\alpha\not\equiv0$ satisfies
\begin{equation}\label{eq:annular-trace}
 \liminf_{R\to\infty}\frac1R\int_{A_o(R)}\tr_\omega\alpha\,\dV_g=0.
\end{equation}
There is a parallel complex line subbundle $L\subset T^{1,0}M$ such that
$\alpha=(\tr_\omega\alpha)\,\omega_L$, where $\omega_L$ is the restriction of
$\omega$ to $L$, extended by zero on $L^\perp$. The same $L$ works for every
such form with this center.
\end{lemma}

\begin{proof}
Let $\sigma$ range over all unit speed rays from $o$, and set
\[
 b(x)=\sup_\sigma\lim_{s\to\infty}\big(s-d_g(x,\sigma(s))\big),
 \qquad u=\log(1+e^b).
\]
The Busemann function $b$ is plurisubharmonic and $1$-Lipschitz
\cite[p.~492]{r26}. We need a positive function to apply Yau's
Liouville theorem after heat regularization. The increasing convex
function $a\mapsto\log(1+e^a)$ has derivative at most one, so $u$
is positive and retains both properties of $b$.

Let $P_t=e^{t\Delta}$ be the scalar heat semigroup. Since $u$ has at most linear growth,
Ni--Tam \cite[Lemmas 1.2 and 1.4, Theorem 3.1(i),(ii)]{r26} give, for all
sufficiently small $t>0$, a smooth function $v=P_tu$ with $|\nabla v|\le1$ and a
semipositive form $\beta=\ddc v$ with parallel kernel. Fix such a $t$. By
positivity of the heat kernel, $v>0$. As in the proof of
Proposition~\ref{prop:finite}, $\|v-u\|_\infty\le C\sqrt t$.
Since $b(\sigma(s))=s$ on each ray from $o$, we have
$v(\sigma(s))\ge s-C\sqrt t$. In particular, $v$ is nonconstant. By Yau's Liouville theorem \cite{r34},
the positive function $v$ cannot be harmonic. Thus
$\Delta v=2\tr_\omega\beta$ is positive somewhere. Since $\ker\beta$
is parallel, $\beta$ has constant positive rank on $M$.
So far we have used only $\Bisec\ge0$. The trace bound
\eqref{eq:annular-trace} will force this rank to be one.

Choose a Lipschitz cutoff $0\le\eta\le1$ equal to one on $B(o,R)$ and zero
outside $B(o,2R)$, with $|d\eta|\le2/R$. Since $d\alpha=0$ and
$\beta=\ddc v$, integration by parts gives
\[
\begin{aligned}
 0\le\int_M\eta\,\alpha\wedge\beta\wedge\omega^{n-2}
 &=-\int_M d\eta\wedge\alpha\wedge\dc v\wedge\omega^{n-2}\\
 &\le\frac{C_n}{R}\int_{A_o(R)}\tr_\omega\alpha\,\dV_g .
\end{aligned}
\]
The last inequality uses $|\nabla v|\le1$ and
$|\alpha|_\omega\le\tr_\omega\alpha$ by semipositivity. Smooth
approximation in $W^{1,1}$ with support in a fixed compact neighborhood
of $\supp\eta$ justifies the integration by parts. Along a sequence
realizing \eqref{eq:annular-trace} the right side tends to zero. Since
$\eta=1$ on any fixed ball for all large $R$, the nonnegative smooth
form $\alpha\wedge\beta\wedge\omega^{n-2}$ vanishes identically.
In a unitary frame diagonalizing $\beta$, this reads
\[
 0=\frac{\alpha\wedge\beta\wedge\omega^{n-2}}{\dV_g}
  =(n-2)!\sum_i\alpha_{i\bar i}\sum_{k\ne i}\beta_{k\bar k}.
\]
At a point where $\alpha\ne0$, some $\alpha_{i\bar i}>0$.
Every summand is nonnegative, so $\beta_{k\bar k}=0$ for $k\ne i$.
Thus $\beta$ has rank one there and hence everywhere. The same
identity gives zero diagonal entries of $\alpha$ on $\ker\beta$.
Since $|\alpha_{i\bar j}|^2\le\alpha_{i\bar i}\alpha_{j\bar j}$,
the corresponding rows and columns vanish. Hence
$L=(\ker\beta)^\perp$ has the asserted property. The construction
of $v$ is independent of $\alpha$.
\end{proof}

\subsection{The deck group and compactness of the base}

\begin{proof}[Proof of Theorem~\ref{thm:annulus}]
Condition \textup{(iii)} implies \textup{(ii)}, and
$A_o(R/2)\subset B(o,R)$ gives \textup{(ii)}$\Rightarrow$\textup{(i)}.
Assume \textup{(i)}. The flat case is immediate, so suppose $M$ is
nonflat. Then $\rho\not\equiv0$, since the bisectional curvatures in
each Ricci trace are nonnegative and determine the full tensor by
polarization. Apply Lemma~\ref{lem:line} to $\rho$ and retain $v$
and $\beta=\ddc v$ from its proof. In particular,
$\ker\beta=L^\perp$ even where $\rho=0$.

\smallskip\noindent\emph{The factors.}
The lifts of $L^\perp$ and $L$ give a holomorphic isometric de Rham
splitting $N^{n-1}\times\Sigma$ of the universal cover
\cite[Theorem~4.76]{Ballmann}. The Ricci-flat factor $N$ has
nonnegative bisectional curvature, so it is flat and holomorphically isometric
to $E=\CC^{n-1}$. The simply connected surface $\Sigma$ has Gaussian curvature
$K\ge0$, $K\not\equiv0$. Since $\beta$ is positive on $L$, the lift of
$v$ is strictly subharmonic on each slice $\{x\}\times\Sigma$, so
$\Sigma$ cannot be compact. By the results of Cohn--Vossen and Huber
\cite[Proposition 1.1]{r14}, we may write $\Sigma=(\CC,h)$ conformally
in its complex orientation. With $dA$ the area element of $h$, we have
\begin{equation}\label{eq:fiber-mass}
                  0<\int_\Sigma K\,dA\le2\pi .
\end{equation}

\smallskip\noindent\emph{A common fixed point.}
Every deck transformation preserves both lifted distributions, so it acts
separately on the two factors. The plane components form a group of holomorphic
automorphisms of $\CC$, hence of affine maps. A nontrivial translation would
yield infinitely many disjoint translates of a small disk of positive curvature
integral, contradicting \eqref{eq:fiber-mass}. Taking linear parts is therefore
injective on this group of plane components, so the group is abelian. If the
group is nontrivial, the unique fixed point of any nonidentity element is fixed
by every element. Choose this point as origin, or any origin for the trivial
group. Since the maps preserve $h$, their derivatives there have modulus one.
This gives the character $\chi$ in \eqref{eq:quotient}.

\smallskip\noindent\emph{The base.}
Restriction to $E\times\{0\}$ gives a free, properly discontinuous action of the
deck group $\Gamma$ on $E$. Thus $B=E/\Gamma$ is complete and flat. The quotient
of $E\times\Sigma$ is a unitary flat holomorphic line bundle over $B$
with totally geodesic zero section. In terms of the respective orbits,
the projection $[x,z]\mapsto[x]$ is a Riemannian submersion.

A ray in the base would now give a ray from $o$ along which $v$
is constant. Indeed, the lift of $v$ is positive and pluriharmonic
on every $E\times\{z\}$ since $\ker\beta=L^\perp$. It is therefore
constant on each such slice by the classical Liouville theorem on the Euclidean factor. If $B$ were noncompact, choose a lift $(x_0,z_0)$
of $o$ and lift a unit speed minimizing ray in $B$ from $[x_0]$ to
a path $x(s)$ in $E$ starting at $x_0$. The horizontal path
$[x(s),z_0]$ has length $s$ up to time $s$. Its endpoints are at
least $s$ apart since they project to points at distance $s$ in $B$.
The path is therefore a ray from $o$, contradicting the growth of
$v$ along every such ray. Thus $B$ is compact, proving \textup{(iv)}.

\smallskip\noindent\emph{The converse and supports.}
On a nonflat quotient in \textup{(iv)}, the base is flat and the
fiber has real scalar curvature $2K$. Thus $S([x,z])=K(z)$.
The fiber distance $d_h(0,z)$
descends to a proper function on $M$, since its closed sublevel sets are bundles
with compact fiber over $B$. This gives the equivalence of compact supports,
using also the restriction to a single closed fiber. Integration in local
product charts yields
\begin{equation}\label{eq:total-on-quotient}
 \int_M S\,\dV_g=\Vol(B)\int_\Sigma K\,dA<\infty .
\end{equation}
This proves \textup{(iii)}, which is immediate in the flat case.
\end{proof}

\subsection{Comparison with earlier rank and splitting results}
The rank bound under condition \textup{(ii)} of Theorem~\ref{thm:annulus}
follows from Shi--Xu \cite[Theorem 1.2 and Remark 2.2]{r29}. In fact, their
proof also gives the bound under \textup{(i)}. The contracted Bianchi identity
gives $\operatorname{div}\Ric_g=\tfrac12 d\Scal_g=dS$, so
$T=Sg-\Ric_g$ is divergence free. Its eigenvalues are
$S-\lambda_i=\sum_{j\ne i}\lambda_j$, each counted twice over $\RR$.
Thus $T$ is nonnegative, has real trace $2(n-1)S$ and is positive
definite wherever $\rank_{\CC}\rho\ge2$.
Retaining the support of the cutoff gradient in \cite[(2.13)]{r29} allows one to
replace the right side of \cite[(2.15)]{r29} by
\[
                   \frac4R\int_{A_o(R)}\tr_g T\,\dV_g .
\]
Along the sequence in \textup{(i)} this tends to zero. Their argument then rules
out a point of positive definiteness. If the bisectional curvature is also
bounded, Yu's splitting theorem \cite[Theorem 1.3]{r36} gives the Euclidean
factor on the universal cover.

For compactly supported $\rho$, one can also apply Schroeder--Ziller
\cite[Theorem 6]{r28} after establishing the rank bound. Indeed, for
$X\in\ker\rho$, the semipositive form $\Rm(X,\bar X,\cdot,\overline{\cdot})$ has
trace zero and hence vanishes. For fixed $Z$, the semipositive
Hermitian form $\Rm(\cdot,\overline{\cdot},Z,\bar Z)$ therefore has
$X$ in its kernel. Polarizing in $Z$ gives
$\Rm(X,\bar Y,Z,\bar W)=0$ for all $Y,Z,W$. By the K{\"a}hler symmetries
only the curvature of one complex line can remain. Thus the
sectional curvature is nonnegative and the metric is flat
off $\supp\rho$. In the nonflat case their theorem gives the real splitting, a
Bieberbach fundamental group of rank $2n-2$ and a compact flat soul.
Lemma~\ref{lem:line} supplies a global parallel complex line under the annular
hypothesis alone, and the growth of $v$ gives compactness of the base even when
$K$ has noncompact support. For non-Ricci-flat gradient steady K{\"a}hler--Ricci
solitons with $\Ric\ge0$, Chan \cite[Theorem 3]{r1} obtained a cigar factor on
the universal cover under \textup{(ii)}.

\begin{remark}[The linear threshold]\label{rem:linear}
Quotient $E$ by translations along $2n-3$ vectors linearly independent over $\RR$ and take the product of
the resulting flat cylinder $\RR\times\mathbb T^{2n-3}$ with a plane $\Sigma$ as
in Theorem~\ref{thm:annulus}. The integral of $S$ over a ball of radius $R$ is
of order $R$. For the upper bound use the base ball of radius $R$ times
$\Sigma$. For the lower bound use the base ball of radius $R/2$ times a fixed
disk of positive curvature integral. The same order holds on dyadic annuli,
using the base annulus with radii $5R/4$ and $3R/2$ times this disk for the
lower bound. A linear upper bound in either \textup{(i)} or \textup{(ii)} is
therefore insufficient.
\end{remark}

\Needspace{6\baselineskip}
\begin{remark}\label{rem:oscillating}
Assume $\Bisec\ge0$. Suppose \eqref{eq:pin} holds with a continuous
weight $\kappa\colon[R_0,\infty)\to(0,1]$ satisfying
$\int_{R_0}^\infty\kappa(t)\,dt/t=\infty$. We claim that
$\Ric=0$ on $\{r\ge R_0\}$ if either
\[
                    V(R)=O(R^n)\qquad\text{or}\qquad S=O(r^{-2}).
\]
No monotonicity of $\kappa$ is required.

In their proof of vanishing under uniform pinching, Ni--Shi--Tam
\cite[(5.8)]{r25} estimate a boundary integral in terms of the trace.
We retain the mixed form $\rho^{n-1}\wedge\omega$ in this estimate
and use pinching only after obtaining a lower bound on thin annuli.
Suppose $\rho$ is positive definite somewhere. Set
\[
 L(R)=\int_{B_R}\Lambda_\rho^n\,\dV_g,\qquad
 f\,\dV_g=\frac{\rho^{n-1}\wedge\omega}{n!},\qquad
 \mathcal M_{n-1}(R)=\int_{B_R} f\,\dV_g .
\]
The functions $L$, $\mathcal M_{n-1}$ and $V$ are locally absolutely
continuous by coarea. In a unitary frame diagonalizing $\rho$,
$nf=\sum_i\prod_{j\ne i}\lambda_j$, so
$\Lambda_\rho^{n-1}/n\le f\le\Lambda_\rho^{n-1}$.
H{\"o}lder's inequality on distance spheres and Bishop--Gromov comparison
give, for almost every $R$,
\begin{equation}\label{eq:thin}
 \mathcal M_{n-1}'(R)^n\le L'(R)^{n-1}V'(R),\qquad
 V'(R)\le 2nV(R)/R .
\end{equation}

Let $w$ be a smooth plurisubharmonic function such that
$c_0=\int_{B_{R_1}}\ddc w\wedge\rho^{n-1}>0$ for some $R_1$.
For $R\ge R_1$ and $h>0$ put $A=B_{R+h}\setminus B_R$,
$b_{R,h}=\sup_A|\nabla w|$ and $\eta=\min\{1,(R+h-r)_+/h\}$.
As in Lemma~\ref{lem:line}, integration by parts with this
Lipschitz cutoff gives
\begin{equation}\label{eq:thin-test}
 \begin{aligned}
 c_0&\le \int_M\eta\,\ddc w\wedge\rho^{n-1}
       =-\int_M d\eta\wedge\dc w\wedge\rho^{n-1}\\
 &\le \frac{C_n b_{R,h}}{h}\int_A\Lambda_\rho^{n-1}\,\dV_g
 \le C_n b_{R,h}\frac{\mathcal M_{n-1}(R+h)-\mathcal M_{n-1}(R)}{h}.
 \end{aligned}
\end{equation}

Put $b_R=\max_{\{r=R\}}|\nabla w|$. By compactness of closed
balls and continuity of $|\nabla w|$, we have $b_{R,h}\downarrow b_R$
as $h\downarrow0$. Thus \eqref{eq:thin-test} gives
$0<c_0\le C_n b_R\mathcal M_{n-1}'(R)$ for almost every $R\ge R_1$.
In particular $b_R>0$ at these radii. Combining this with
\eqref{eq:thin} yields
\begin{equation}\label{eq:thin-gradient}
 L'(R)\ge c\left(\frac{R}{V(R)b_R^n}\right)^{1/(n-1)} .
\end{equation}
To obtain $L'(R)\ge c'/R$, it therefore suffices to find such a
function $w$ with $b_R V(R)^{1/n}\le CR$ for large $R$.

If $V(R)=O(R^n)$, take the function $v$ constructed in the first
part of the proof of Lemma~\ref{lem:line}, before
\eqref{eq:annular-trace} is used. Then $b_R\le1$. Since $\ddc v$
has positive rank everywhere and $\rho$ is positive definite on
an open set, $c_0>0$ for $R_1$ sufficiently large.

If $S=O(r^{-2})$, then $\Lambda_\rho\le S$ and positivity at one
point give $\AVR(g)>0$ by Corollary~\ref{cor:decay}. Summing over
dyadic annuli gives $\int_{B_t}S\,\dV_g\le Ct^{2n-2}$ for $t\ge1$
since $n\ge2$. Thus the average of $S$ over $B_t$ is $O(t^{-2})$.
As $|\rho|_\omega\le S$ and $S$ is bounded, the averages of
$|\rho|_\omega$ are integrable in $dt$ on $(0,\infty)$ and those
of $|\rho|_\omega^2$ tend to zero. For the potential $u$ constructed
by Ni--Shi--Tam \cite[Theorem~5.1, Corollary~1.2(ii) and (5.7)]{r25},
the pointwise and fixed-center average bounds on $S$ give
\[
       \ddc u=\rho,\qquad \Delta u=2S,\qquad |\nabla u|=O(r^{-1}).
\]
Taking $w=u$ gives $c_0=\int_{B_{R_1}}\rho^n>0$ for large $R_1$.
Now $b_R\le C/R$ and Bishop--Gromov gives $V(R)^{1/n}\le C R^2$.

In either case, \eqref{eq:thin-gradient}, coarea, \eqref{eq:pin} and Proposition~\ref{prop:finite}
give, for $T$ sufficiently large,
\[
 c\int_T^\infty\kappa(t)\,\frac{dt}{t}
 \le\int_T^\infty\kappa(t)L'(t)\,dt
 =\int_{\{r\ge T\}}\kappa(r)\Lambda_\rho^n\,\dV_g
 \le\int_M\frac{\rho^n}{n!}<\infty .
\]
This contradicts divergence. Hence $\lambda_{\min}\equiv0$ and
\eqref{eq:pin} forces $\Ric=0$ throughout $\{r\ge R_0\}$.
\end{remark}

\section{Volume growth and holomorphic functions}\label{sec:growth}

\subsection{The quadratic volume coefficient}
In the nonflat case of Theorem~\ref{thm:annulus}, put
\[
     b_0=\Vol(B),\qquad
     \theta=\frac{1}{2\pi}\int_\Sigma K\,dA\in(0,1].
\]
On every such quotient $\rho^n$ vanishes identically, whereas
\eqref{eq:total-on-quotient} gives $\int_M S\,\dV_g=2\pi b_0\theta$.
The same $\theta$ determines the asymptotic area ratio of the fiber.
To recover the quadratic volume coefficient of $M$, it suffices to
measure the effect of the compact base on the volumes of large balls.

\begin{proposition}\label{prop:volume}
Identity \eqref{eq:balance} holds at every center $p$, even without compact support of $K$.
\end{proposition}

\begin{proof}
Let $d_M$ and $d_B$ be the distances on $M$ and $B$. For
$p=[x_0,0]$ on the zero section put $y_0=[x_0]$. Every rotation in
the image of $\chi$ fixes $0$ and preserves $h$. Minimizing the
squared product distance over $\Gamma$ therefore gives
\begin{equation}\label{eq:product-distance}
 d_M(p,[x,z])^2=d_B(y_0,[x])^2+d_h(0,z)^2 .
\end{equation}
Write $A(t)$ for the area of $B_h(0,t)$ and $\dV_B$ for the volume
element of $B$. Integrating over the fibers gives, for every $R>0$,
\begin{equation}\label{eq:all-radii}
 V_p(R)=\int_{B_B(y_0,R)}
       A\big(\sqrt{R^2-d_B(y_0,y)^2}\big)\,\dV_B(y),
\end{equation}
where $B_B(y_0,R)$ is the ball in the base.
By Bishop--Gromov comparison, $A(t)/t^2$ is nonincreasing with limit
$\pi$ at zero.
Thus for $0\le s\le R$,
\[
 A(R)-A(s)\le (1-s^2/R^2)A(R)\le\pi(R^2-s^2).
\]
For $R>\operatorname{diam}B$, taking $s=\sqrt{R^2-d_B(y_0,y)^2}$
and integrating gives
\begin{equation}\label{eq:volume-defect}
 0\le b_0A(R)-V_p(R)\le \pi\int_B d_B(y_0,y)^2\,\dV_B(y).
\end{equation}
By \eqref{eq:fiber-mass} the area formula of Hartman \cite{r11} and Shiohama
\cite{r30}, as stated in \cite[Proposition 1.2]{r14}, gives
$\lim_{R\to\infty}A(R)/(\pi R^2)=1-\theta$. Together with
\eqref{eq:total-on-quotient} and \eqref{eq:volume-defect} this proves
\eqref{eq:balance} on the zero section. For any other center the inclusions of
balls with radii shifted by the distance between centers give the same limit.
\end{proof}

In the discussion following \cite[Corollary~1.4]{r23}, Ni asked
whether the quantity in \eqref{eq:gap} has a limit. Liu \cite[Theorem~2]{r16} proved existence
of the limit, possibly infinite, for complete noncompact K{\"a}hler
manifolds with $\Bisec\ge0$. On the quotients above it depends only
on the total curvature of the fiber. Indeed,
\eqref{eq:total-on-quotient} and \eqref{eq:balance} give
\[
 \lim_{R\to\infty}\frac{R^2}{V_p(R)}\int_{B(p,R)} S\,\dV_g
   =\begin{cases}
      2\theta/(1-\theta), & 0<\theta<1,\\
      +\infty, & \theta=1 .
    \end{cases}
\]

\begin{proof}[Proof of Theorem~\ref{thm:structure}]
Under $\Bisec\ge0$ the top Ricci integral is finite by
Proposition~\ref{prop:finite}. Suppose \eqref{eq:pin} holds with
$I(\kappa)=\infty$. Then Theorem~\ref{thm:criterion}\textup{(i)} gives $\rho=0$ on $\{r\ge R_0\}$. Thus
$S$ is integrable, and Theorem~\ref{thm:annulus} applies. In the nonflat case it
gives \eqref{eq:quotient} with $K$ compactly supported, and
Proposition~\ref{prop:volume} gives \eqref{eq:balance}. Conversely, in each such
quotient the Ricci tensor has compact support, so \eqref{eq:pin} holds for all
sufficiently large $R_0$. It also holds on every flat manifold.
\end{proof}

In particular, under the hypotheses of Theorem~\ref{thm:structure},
\eqref{eq:pin} forces flatness if $M$ contains no compact complex hypersurface.
Indeed, the zero section would be such a hypersurface. This applies to Stein
manifolds since $n\ge2$.

\Needspace{8\baselineskip}
\begin{corollary}\label{cor:finitepi}
Under the hypotheses of Theorem~\ref{thm:structure}, if \eqref{eq:pin}
holds and $\pi_1(M)$ is finite, then $M$ is holomorphically isometric
to Euclidean $\CC^n$.
\end{corollary}
\begin{proof}
In the nonflat case $E\times\Sigma$ is simply connected, so
$\pi_1(M)\simeq\Gamma$. If $\Gamma$ were finite, the compact base
$B=E/\Gamma$ would have the noncompact space $E=\CC^{n-1}$ as a
finite cover. Thus $M$ is flat. Its universal cover is holomorphically
isometric to $\CC^n$, where the finite deck group fixes the barycenter
of any orbit. Freeness makes the group trivial.
\end{proof}

\subsection{Two growth rates and an intermediate example}
When $\theta=1$, the quadratic coefficient vanishes. In the pinching problem,
compact support of $K$ determines the order of growth even in this case.

\Needspace{6\baselineskip}
\begin{proposition}\label{prop:fiber-growth}
Suppose $K$ has compact support and write $h=e^{-2p_0(z)}|dz|^2$. The limit
$c=\lim_{|z|\to\infty}(p_0(z)-\theta\log|z|)$ exists. At every center $p$,
\begin{equation}\label{eq:fiber-orders}
 V_p(R)=\begin{cases}
 \pi b_0(1-\theta)R^2+O(R), & 0<\theta<1,\\
 2\pi b_0e^{-c}R+O(1), & \theta=1 .
 \end{cases}
\end{equation}
\end{proposition}

\begin{proof}
Write $z=x+\ii y$, let $\mu=K\,dA$ and set
\[
                 P(z)=\frac{1}{2\pi}\int_\CC \log|z-\zeta|\,d\mu(\zeta).
\]
The density of $\mu$ is smooth and compactly supported. With
$\Delta_{\RR^2}=\partial_x^2+\partial_y^2$ and $\delta_0$ the unit
point mass at the origin, the identity
$\Delta_{\RR^2}\log|z|=2\pi\delta_0$ and the curvature formula
$K\,dA=\Delta_{\RR^2}p_0\,dx\,dy$ show that $p_0-P$ is harmonic.
Uniformly for $\zeta\in\supp\mu$, we have
$\log|z-\zeta|=\log|z|+O(|z|^{-1})$ as $|z|\to\infty$. Thus
$P(z)=\theta\log|z|+O(|z|^{-1})$ and $P$ is bounded below.
Consequently the flat metric $e^{-2(p_0-P)}|dz|^2=e^{2P}h$
dominates a positive multiple of the complete metric $h$. An
orientation-preserving isometry from this simply connected flat surface to the
Euclidean plane is a biholomorphism of $\CC$, hence affine. Consequently $p_0-P$
is a constant $c$, and
\begin{equation}\label{eq:potential-expansion}
                  p_0(z)=c+\theta\log|z|+O(|z|^{-1}).
\end{equation}

For large coordinate radii $s=|z|$ put
\[
 T(s)=\begin{cases}
 e^{-c}s^{1-\theta}/(1-\theta), & \theta<1,\\
 e^{-c}\log s, & \theta=1 .
 \end{cases}
\]
We claim that $d_h(0,z)=T(|z|)+O(1)$ uniformly in direction.
By \eqref{eq:potential-expansion}, for some $C>0$ and all $s\ge S_0>C$,
\[
 e^{-c}s^{-\theta}(1-C/s)\le e^{-p_0(z)}
                 \le e^{-c}s^{-\theta}(1+C/s).
\]
Integrating the upper bound along a radius gives the required upper
estimate. For the lower bound set $q(s)=e^{-c}s^{-\theta}(1-C/s)$.
The length element dominates $q(s)|ds|$ on $s\ge S_0$.
Given any piecewise smooth path
from $0$ to $z$ with $|z|>S_0$, let $\gamma$ be the portion after its
last crossing of $s=S_0$. Then
\[
 \operatorname{Length}_h(\gamma)\ge\int_\gamma q(s)|ds|
 \ge\left|\int_\gamma q(s)\,ds\right|
 =\int_{S_0}^{|z|}q(u)\,du=T(|z|)+O(1).
\]
The last error is uniform in the path because
$\int_{S_0}^\infty u^{-1-\theta}\,du<\infty$.

By \eqref{eq:potential-expansion} the area of a coordinate disk is
\[
 \int_{|z|<s} e^{-2p_0(z)}\,dx\,dy
   =2\pi e^{-2c}\int_1^s u^{1-2\theta}\,du
      +O\left(1+\int_1^s u^{-2\theta}\,du\right).
\]
For $\theta<1$ this is $\pi(1-\theta)T(s)^2+O(T(s))$,
since the error term is bounded by $O(s^{1-2\theta})$ for
$0<\theta<1/2$, by $O(\log s)$ for $\theta=1/2$ and by $O(1)$
for $1/2<\theta<1$.
For $\theta=1$ it is $2\pi e^{-c}T(s)+O(1)$. Enclosing the
geodesic ball between the coordinate disks with $T(s)=R\pm C$ proves the
corresponding estimates for $A(R)$. Now apply \eqref{eq:volume-defect}. A fixed
change of center shifts radii by at most a constant and preserves both
conclusions.
\end{proof}

\begin{example}[Intermediate growth without compact support]\label{ex:intermediate}
In geodesic polar coordinates $(t,\varphi)$ on the plane, with
$\varphi$ of period $2\pi$, consider for $0<\nu<1$ the metric
\[
 dt^2+a(t)^2\,d\varphi^2,\qquad a(t)=t(1+t^2)^{(\nu-1)/2},\qquad t\ge0.
\]
The function $a$ extends smoothly and oddly across $0$ with
$a'(0)=1$. The metric is therefore smooth at the origin and is
complete since $t$ ranges over $[0,\infty)$. Its curvature is
\[
 K(t)=-a''(t)/a(t)=(1-\nu)\frac{3+\nu t^2}{(1+t^2)^2}>0.
\]
Since $a'(t)=(1+\nu t^2)(1+t^2)^{(\nu-3)/2}\to0$, we obtain
$\theta=\int_0^\infty K(t)a(t)\,dt=a'(0)-\lim_{t\to\infty}a'(t)=1$.
The fiber area is
$A(R)=2\pi\int_0^R a(t)\,dt\sim 2\pi R^{1+\nu}/(1+\nu)$.
Taking the product
with a compact flat complex torus of dimension $n-1$ and volume $b_0$ gives
$V_p(R)\sim 2\pi b_0 R^{1+\nu}/(1+\nu)$ by \eqref{eq:volume-defect} and a change
of center. Thus the linear growth in \eqref{eq:fiber-orders} for $\theta=1$ can
fail without compact support.
\end{example}

\subsection{Holomorphic functions and fiber rotations}
Fix the base and the fiber, allowing $K$ to have noncompact support.
By \eqref{eq:all-radii}, the volumes of balls centered at corresponding
points of the zero section are independent of $\chi$ at every radius.
A monomial $z^k$ on the fiber, on the other hand, descends to the
quotient exactly when $\chi^k=1$. Compactness of $B$ forces every
holomorphic function on the quotient to lift to a function of $z$
alone. Its possible Taylor degrees therefore detect the order of
the image of $\chi$. Write $\mathcal O(M)$ for the space of
holomorphic functions on $M$. For $d\ge0$ put
\[
       \mathcal O_d(M)=\{F\in\mathcal O(M): |F|\le C_F(1+r)^d
              \text{ for some } C_F<\infty\}.
\]

\begin{proposition}\label{prop:functions}
For the nonflat quotient in Theorem~\ref{thm:annulus} the following hold.
\begin{enumerate}
\item If $\chi(\Gamma)$ is infinite, every holomorphic function on every
connected finite cover of $M$ is constant.
\item If $\chi(\Gamma)$ has finite order $m$, the cover associated with
$\ker\chi$ is a product. The holomorphic functions on $M$ lift precisely to the
functions $G(z^m)$ with $G$ entire. For every real $d\ge0$,
\begin{equation}\label{eq:dimension-fiber}
                \dim_{\CC}\mathcal O_d(M)
                 =1+\left\lfloor\frac{d(1-\theta)}{m}\right\rfloor .
\end{equation}
\end{enumerate}
\end{proposition}

\begin{proof}
For $F\in\mathcal O(M)$ write its lift to $E\times\CC$ as
$\widetilde F(x,z)=\sum_{k\ge0}a_k(x)z^k$. The coefficients are
holomorphic on $E$. Comparing powers of $z$ in
$\widetilde F(A_\gamma x+b_\gamma,\chi(\gamma)z)=\widetilde F(x,z)$
gives
\[
 a_k(A_\gamma x+b_\gamma)=\chi(\gamma)^{-k}a_k(x).
\]
Thus $|a_k|$ descends to the compact base, so $a_k$ is bounded
on $E$ and hence constant. A nonzero coefficient requires $\chi^k=1$.
If $\chi(\Gamma)$ is infinite, only $k=0$ is possible. For any
subgroup $\Gamma'\subset\Gamma$ of finite index the base
$E/\Gamma'$ is still compact and $\chi(\Gamma')$ has finite index in
$\chi(\Gamma)$, so the same argument proves \textup{(i)} on every
connected finite cover. In \textup{(ii)} the admissible exponents are
exactly the multiples of $m$, and $(E/\ker\chi)\times\Sigma$ is the
indicated product cover.

For the growth assertion we use Li--Tam \cite[Corollaries 3.3 and 3.4]{r14} on
the complete simply connected plane $\Sigma$ with $K\ge0$ and finite total
curvature. Equations (3.8) and (3.9) there give, for every $\eps>0$ and all
sufficiently large $|z|$,
\[
 C^{-1}|z|^{1-\theta}\le 1+d_h(0,z)\le C_\eps |z|^{1-\theta+\eps}.
\]
By \eqref{eq:product-distance}, for any point $p$ on the zero section,
\[
 |r([x,z])-d_h(0,z)|\le d_M(o,p)+\operatorname{diam}B .
\]
Thus the same bounds hold with $r([x,z])$ in place of $d_h(0,z)$
after adjusting the constants. For $F\in\mathcal O_d(M)$, Cauchy's
estimate on a fiber gives, for large $s$,
\[
 |a_k|\le s^{-k}\max_{|z|=s}|\widetilde F(x,z)|
      \le C_{F,\eps}s^{d(1-\theta+\eps)-k}.
\]
If $k>d(1-\theta)$, choose $\eps>0$ making the exponent negative
and let $s\to\infty$. Conversely, the lower distance bound admits
every invariant monomial with $k\le d(1-\theta)$, including equality.
Counting multiples of $m$ gives \eqref{eq:dimension-fiber}, also
when $\theta=1$.
\end{proof}

\begin{corollary}\label{cor:differentials}
Suppose $\Bisec\ge0$ and \eqref{eq:pin} holds for a positive nonincreasing
weight with $I(\kappa)=\infty$. If two global holomorphic functions have
differentials linearly independent over $\CC$ at a point, then $M$ is flat.
\end{corollary}
\begin{proof}
Otherwise Theorem~\ref{thm:structure} and Proposition~\ref{prop:functions} show
that both functions lift to functions of $z$ alone. The wedge product of their
differentials therefore vanishes identically.
\end{proof}

\begin{example}[Three characters on the same base]\label{ex:characters}
For $0<\theta\le1$ choose a nonnegative $q\in C_c^\infty((1,2))$
of integral $\theta$ and extend it by zero. Solve $a''=-q$, $a(0)=0$,
$a'(0)=1$ on $[0,\infty)$. Since
$a'\ge0$ and $a(t)=t$ near zero, the metric $h=dt^2+a(t)^2\,d\varphi^2$ is
Euclidean near the origin and complete, with $t$ the distance from the origin.
It has $K=q/a$ for $t>0$ and total curvature $2\pi\theta$. The coordinate
\[
                 z=\exp\left(\int_1^t\frac{ds}{a(s)}\right)e^{i\varphi}
\]
satisfies $|dz|^2=(|z|/a(t))^2h$ for $t>0$ and agrees with
$t e^{i\varphi}$ near $0$. For $t\ge2$ the function $a(t)$ is affine
with slope $1-\theta$, so the integral diverges at infinity.
Thus $z$ identifies the surface conformally with $\CC$ and the circle
action with the usual rotations.

Fix $0<\theta<1$ and a full lattice $\Gamma$ in $E$. Let one basis element act
on the fiber by the identity, a rotation of order $m>1$, or an irrational
rotation, and let the others act trivially. By \eqref{eq:all-radii},
balls at corresponding points on the zero section have the same volume for every
radius. The allowed Taylor degrees are respectively
\[
 \{0,1,2,\ldots\},\qquad \{0,m,2m,\ldots\},\qquad \{0\}.
\]
The first product attains the quadratic bound in Theorem~\ref{thm:support} with
$\alpha=\rho$. The second becomes a product on a finite cover. In the third, no
connected finite cover can have a holomorphic $\CC$ factor by
Proposition~\ref{prop:functions}. For $\theta=1$ all three have linear volume
growth and only constant functions of polynomial growth, although $z$ and $z^m$
still descend in the first and second cases, respectively.
\end{example}

\section{Further questions}\label{sec:questions}

For the radial metrics of Section~\ref{sec:models}, a ball centered
at the origin satisfies
\[
 \mathcal M_j(R)=V(R)^{1-j/n}\mathcal M_n(R)^{j/n},
 \qquad
 \mathcal M_j(R)=\frac1{n!}\int_{B_R}\rho^j\wedge\omega^{n-j}.
\]
On a compact K{\"a}hler manifold with $\rho\ge0$, the
Khovanskii--Teissier log-concavity inequality in the form of
\cite[Theorem~2.11]{XWang} gives the corresponding lower bound for
integrals over the whole manifold. One can apply the theorem to
$\rho+\eps\omega$ and $\omega$ and let $\eps\downarrow0$. X.~Wang
\cite[Theorem~1.1]{XWang} also treated closed semipositive forms
dominated by a common complete K{\"a}hler form of finite volume.

A geodesic ball can fail this comparison even on a product of
two nonnegatively curved planes. Dai--Liu \cite[Section~24.1]{DaiLiu}
used products of positively curved planes to test the exponent
in their bound for the top Ricci integral. Here we concentrate
the curvature of each factor in a short annulus. Take two copies
of the surface $\Sigma$ in Example~\ref{ex:characters}, with
$\theta=1/6$ and $\supp q\subset(1,3/(2\sqrt2))$.
Write $m=2\pi\theta$ and let $A(t)$ be the area of the disk of radius
$t$ about the origin of $\Sigma$. Since $5t/6\le a(t)\le t$,
we have $5\pi t^2/6\le A(t)\le\pi t^2$.
At $R=3/2$ the product ball about $(0,0)$ contains the product
of the two curvature supports, so $\mathcal M_2(R)=m^2$.
By symmetry,
\[
 \mathcal M_1(R)=\int_{t<R} A\big(\sqrt{R^2-t^2}\big)K\,dA
 \le\pi m(R^2-1),\qquad
 V(R)\ge (5/6)^2\pi^2R^4/2 .
\]
Here $t$ denotes distance from the origin on the first factor.
The first inequality uses $K=0$ for $t\le1$, and the second
follows by comparing each polar density with $5t/6$.
At large radii $a(t)/t\to5/6$. Rescaling the polar coordinates in
the disk and in the product ball gives $A(t)\sim5\pi t^2/6$ and
$V(R)\sim(5/6)^2\pi^2R^4/2$. On the fixed support of $K$,
$A(\sqrt{R^2-t^2})/R^2\to5\pi/6$ uniformly. Hence
$\mathcal M_1(R)/R^2\to5\pi m/6$. For
$D(R)=\mathcal M_1(R)/\sqrt{V(R)\mathcal M_2(R)}$ whenever
$\mathcal M_2(R)>0$, we have
\[
             D(3/2)\le 2\sqrt2/3<1,\qquad
             \lim_{R\to\infty}D(R)=\sqrt2 .
\]
Thus the same product violates the comparison at one radius and
satisfies it strictly at infinity. The radial identity
\eqref{eq:radmixed} shows that the coefficient one in the following
question cannot be increased.

\Needspace{10\baselineskip}
\begin{question}\label{q:mixed}
Suppose $\Ric\ge0$, $\AVR(g)>0$ and $\rho$ is positive definite
somewhere. With $\mathcal M_n(\infty)=\int_M\rho^n/n!$, does
\[
 \liminf_{R\to\infty}\frac{\mathcal M_j(R)}{V(R)^{1-j/n}}
 \ \ge\ \mathcal M_n(\infty)^{j/n}
\]
hold for every $1\le j<n$?
\end{question}

The proposed lower bound has the same order $R^{2(n-j)}$ as the
upper bound in Yang's question \cite[Question~1.2]{r33}. With
quadratic curvature decay and a $\mathbb Q$-Gorenstein tangent cone
at infinity, Liu \cite[Theorem~1, Proposition~1 and Lemma~2]{LiuII}
proved existence of the limits of $R^{2j-2n}\mathcal M_j(R)$.
On the cone the mixed integrals of $\ddc\log|\Omega|^2$ and the
cone K{\"a}hler form in his Lemma~2 form a geometric progression.
Here $\Omega$ is a homogeneous pluricanonical form as in that lemma.
The passage from $M$ to the cone in his Proposition~1 applies to
$j<n$. The comparison in Question~\ref{q:mixed} involves the top-degree
mass $\mathcal M_n(\infty)$ on $M$ itself.

For $j=1$, $n\mathcal M_1(R)=\int_{B_R}S\,\dV_g$.
Under the hypotheses of Question~\ref{q:mixed}, Dai--Liu
\cite[Theorem~24.1]{DaiLiu} proved that $\mathcal M_n(\infty)$ is
finite and that at least one tangent cone at infinity has nonzero
scalar curvature measure. The coefficient in Question~\ref{q:mixed} would give a lower
bound along every sequence of radii, determined by $\mathcal M_n(\infty)$ and the asymptotic volume ratio alone.

For $j=n-1$ the proposed bound concerns the cumulative mass
$\mathcal M_{n-1}(R)$. Oscillating pinching weights can concentrate
on short intervals of radii. Even a lower bound of order $R^2$ for
this mass gives no corresponding estimate on those intervals.
In contrast, if $\mathcal M_{n-1}'(R)\ge cR$ for almost every large
$R$, then \eqref{eq:thin}, valid under $\Ric\ge0$, gives
\[
 L'(R)\ge c'/R,\qquad L(R)=\int_{B_R}\Lambda_\rho^n\,\dV_g .
\]
On the other hand, \eqref{eq:pin} gives
$\int_{R_0}^\infty\kappa(t)L'(t)\,dt\le\int_M\rho^n/n!$.
If the derivative bound holds whenever $\rho$ is positive definite
somewhere, divergence of $I(\kappa)$ and finiteness of the top
integral exclude such a point. Pinching then forces $\rho$ to vanish
on the original exterior region.

The radial identity \eqref{eq:radweight} excludes divergent weights
even without monotonicity in the examples of Section~\ref{sec:models}.
Remark~\ref{rem:oscillating} gives two affirmative cases under
$\Bisec\ge0$. We ask for exterior vanishing without any lower
bound on volume growth, in particular when $\AVR(g)=0$.

\Needspace{10\baselineskip}
\begin{question}\label{q:weight}
Suppose $\Ric\ge0$ and $\int_M\rho^n<\infty$, with no assumption on
volume growth. Let $R_0>0$ and let $\kappa:[R_0,\infty)\to(0,1]$ be
continuous with $\int_{R_0}^\infty\kappa(t)\,dt/t=\infty$. If
$\lambda_{\min}\ge\kappa(r)\lambda_{\max}$ on $\{r\ge R_0\}$, must
$\Ric$ vanish on this same exterior region?
\end{question}

\Needspace{10\baselineskip}
\bigskip
\noindent\textbf{Acknowledgements.}
I am deeply grateful to Professor Ren Xin-An for his continued encouragement and support over the years.

\smallskip
\noindent\textbf{Use of AI.}
During the preparation of this work, the author used AI tools, particularly ChatGPT, to explore proof strategies, assist with asymptotic calculations, and refine the presentation. The author verified and revised all AI-generated suggestions incorporated into the paper and takes full responsibility for its mathematical content, references, and final text.

\end{document}